\documentclass[11pt,letterpaper]{article}
\usepackage[T1]{fontenc}
\usepackage{lmodern,microtype,amsmath,amssymb,amsthm,mathtools}
\usepackage[margin=1.02in]{geometry}
\usepackage{enumitem,xcolor}
\usepackage[colorlinks=true,linkcolor=blue!45!black,citecolor=blue!45!black,urlcolor=blue!45!black]{hyperref}
\hypersetup{pdftitle={The Mézard–Parisi ansatz via the Franz–De Sanctis identities}}
\numberwithin{equation}{section}
\newtheorem{theorem}{Theorem}[section]
\newtheorem{lemma}[theorem]{Lemma}
\newtheorem{proposition}[theorem]{Proposition}
\newtheorem{corollary}[theorem]{Corollary}
\theoremstyle{definition}
\newtheorem{definition}[theorem]{Definition}
\newtheorem{example}[theorem]{Example}
\newtheorem{remark}[theorem]{Remark}
\allowdisplaybreaks

\newcommand{\E}{\mathbb E}
\newcommand{\Prb}{\mathbb P}
\newcommand{\N}{\mathbb N}
\newcommand{\R}{\mathbb R}
\newcommand{\cP}{\mathcal P}
\newcommand{\cL}{\mathcal L}
\newcommand{\cF}{\mathcal F}

\newcommand{\cT}{\mathcal T}
\newcommand{\supp}{\operatorname{supp}}
\newcommand{\PD}{\mathrm{PD}}

\newcommand{\Pois}{\operatorname{Pois}}

\newcommand{\ind}{\mathbf 1}
\newcommand{\br}[1]{\langle #1\rangle}
\newcommand{\doublehat}[1]{\skew{6}{\widehat}{\widehat{#1}}}
\newcommand{\MP}{M\'ezard--Parisi}

\title{The M\'ezard--Parisi ansatz\\ via the Franz--De Sanctis identities}
\author{Dmitry Panchenko\thanks{Department of Mathematics, University of Toronto, panchenk@math.toronto.edu. Partially supported by an NSERC grant.}
}
\date{}
\begin{document}
\maketitle
\begin{abstract}
We show that if the asymptotic Gibbs measure of a spin glass model satisfies the Franz--De Sanctis identities, then its spin distribution satisfies the M\'ezard--Parisi ansatz. More precisely, for spins in a compact metric space, these identities characterize the weak closure of the finite-depth M\'ezard--Parisi spin distributions. Like the Ghirlanda--Guerra identities, the Franz--De Sanctis identities can be enforced by a small perturbation under a concentration assumption on the free energy. In this sense the M\'ezard--Parisi ansatz for the spin distributions is as universal as the Parisi ansatz for the overlaps.
\end{abstract}

\section{Introduction}\label{sec:intro}

The \MP\ ansatz~\cite{Bethe} for diluted mean-field spin glasses builds on the Parisi solution of the fully connected Sherrington--Kirkpatrick (SK) model~\cite{SKoriginal}. In his original work~\cite{Parisi79,Parisi80}, Parisi proposed a formula for the free energy based on an ultrametric parametrization of the replica matrix. He later related the order parameter in this solution to the distribution of the overlap of two replicas sampled independently from the Gibbs measure~\cite{Parisi83}. In the work of M\'ezard, Parisi, Sourlas, Toulouse and Virasoro~\cite{M1,M2}, the ultrametricity of the replica matrix was given a geometric interpretation: the pure states of the model are organized in a hierarchy by their mutual overlaps. The physical theory that grew out of this interpretation is described in the book~\cite{MPV}.

In the setting of diluted spin glass models, the \MP\ ansatz~\cite{Bethe} is closely related to a property usually called reproducibility, already studied in the SK model by M\'ezard and Virasoro~\cite{MV}. It is often expressed by saying that the multioverlap of several replicas is determined by their pairwise overlaps~\cite{Parisi17}. More concretely, the MP trials defined in Section~\ref{sec:results} describe the magnetizations at each site across the pure states of a hierarchical tree. These trials generalize the additive Gaussian cavity fields of fully connected models and serve as the functional order parameter in the cavity calculation that leads to the \MP\ variational formula for the free energy.

A decisive step toward the first proof of the Parisi formula for the SK model was Francesco Guerra's replica symmetry breaking interpolation~\cite{GuerraRSB}. It gave the Parisi upper bound for the free energy and led to Talagrand's proof of the formula for the SK model and mixed even $p$-spin models~\cite{TalagrandParisi}. 
An earlier idea of Guerra~\cite{GuerraOverlap}, developed in his joint work with Ghirlanda~\cite{GG}, was to use self-averaging to derive identities for the overlaps. It was shown in~\cite{BR} that, assuming ultrametricity, the Ghirlanda--Guerra identities determine the distribution of the overlap array from the law of a single overlap. An important step toward proving ultrametricity was taken by Arguin and Aizenman~\cite{AA}, who used a robust form of the stochastic stability introduced by Aizenman and Contucci~\cite{AC}. The Ghirlanda--Guerra identities themselves were later shown to imply ultrametricity~\cite{Ultra,SK}. Once this structure was understood, the cavity calculation of Aizenman, Sims and Starr~\cite{ASS} gave a direct proof of the matching lower bound and of the Parisi formula for general mixed \(p\)-spin models~\cite{PanchenkoParisi}.

The work of Franz and his collaborators brought both of Guerra's ideas into the study of diluted models. Franz and Leone~\cite{FL} adapted the interpolation to obtain an upper bound for the free energy, later extended to arbitrary depth in~\cite{PT}. Franz and De Sanctis~\cite{FdS} developed the corresponding self-averaging identities for multioverlaps, following earlier work of Franz, Leone and Toninelli~\cite{FLT}. In the replica-symmetric setting of Bayesian inference, these identities have been used to prove concentration of all multioverlaps~\cite{BP}. Here we show that the spin distributions satisfying the Franz--De Sanctis identities are precisely those that can be approximated by MP trials. For diluted models admitting the Franz--Leone upper bound, this gives the description of the spins needed for the matching cavity lower bound.

The \MP\ formula was recently proved for several such models in~\cite{MP,MP-Potts}, building on ideas from the finite-RSB case~\cite{rRSB} (see also \cite{OAI}). Using the main result below, one can now give a more direct proof by much the same argument as in the fully connected case. We omit the derivation of the formula here, since once the spin distribution is understood, the remaining cavity calculation is standard. In Appendix~\ref{sec:pert} we show how a small perturbation enforces the Franz--De Sanctis identities under a mild concentration assumption on the free energy. The argument closely parallels the usual derivation of the Ghirlanda--Guerra identities.

One important feature of the \MP\ ansatz is that the internal tree of states may have more levels than the physical overlap can distinguish. For example, in a genuine $k$-step MP trial the physical overlap may take only two values, as in the $1$-RSB case. Such trials are included in the infimum in the variational formula for the free energy, and their multioverlaps are determined by the genealogy of the replicas on the internal tree. Since the Franz--De Sanctis identities hold for every MP trial, these examples show that the identities alone cannot force the physical overlaps to reveal the whole tree. The obstacle is therefore to discover the internal tree while proving it exists, i.e. that the spin distribution can be approximated by an MP trial. Here the Ghirlanda--Guerra identities, which follow from the Franz--De Sanctis identities, allow us to use ultrametricity to construct the tree, although we have to apply them not to the usual overlap, but to generalized overlaps of the magnetization profiles and then, recursively, to overlaps of the cluster fields corresponding to ancestor states.\vspace{-3mm}

\paragraph{Acknowledgement.} The proofs in this paper were found using ChatGPT Astra 6.2. I also used it in writing the paper.

\subsection{The main result}\label{sec:results}

\paragraph{Asymptotic Gibbs measures and multioverlaps.} Let $S$ be a compact metric space with a Borel probability measure $\rho$. Consider a spin glass model with a random Hamiltonian $H_N(\sigma)$ with spin configurations $\sigma=(\sigma_1,\ldots,\sigma_N)\in S^N$ whose law is invariant under permutations of the sites $1\leq i\leq N$. Its Gibbs measure is
$$
 G_N(d\sigma)=\frac{1}{Z_N}\exp H_N(\sigma)\,\rho^{\otimes N}(d\sigma),
$$
where $Z_N$ is the partition function. Conditionally on $G_N$, sample independent replicas $\sigma^1,\sigma^2,\ldots$ and record the array of their spins $(\sigma_i^\ell)$. After averaging over the disorder, the array is exchangeable in sites and replicas separately. By compactness, along a subsequence its law converges to that of a separately exchangeable $S$-valued array, which we denote by $X=(X_i^\ell)$.

The Aldous--Hoover representation \cite{Aldous,Hoover} (see also \cite{Spins, SK}) gives a description of this limit. Namely, if we denote by $\cP(S)$ the space of probability measures on $S$, there exists a random probability measure $G$ on measurable profiles $m \colon [0,1]\to\cP(S)$, identified up to equality almost everywhere, such that the spins can be generated as follows. Given $G$, take independent replicas $m_\ell\sim G$. Let $(v_i)$ be iid uniform sites on $[0,1]$, independent of $G$ and the profiles. Given these profiles and sites, the spins $X_i^\ell$ are independent with laws $m_\ell(v_i)$,
$$
\Prb(X_i^\ell \in A \mid G, (m_\ell), (v_i)) = m_\ell(v_i)(A).
$$
We will use the standard brackets $\br{\,\cdot\,}$ notation to denote expectation over the replica profiles and spin draws with $G$ and the sites fixed. We write $\E$ for the remaining expectation, or for the full expectation when the replica sampling is implicit. We write $\cL_G=\cL_G\big((X_i^\ell)\big)$ for the spin law averaged over all this randomness. All spaces of probability measures carry the topology of weak convergence.

For a real-valued function $f\in C(S)$ and $\mu\in \cP(S)$, denote
\begin{equation}\label{eq:muf}
 \mu(f)=\int_S f(s)\,\mu(ds).
\end{equation}
Since $m_\ell(v_i)\in \cP(S)$, with this notation, for a finite set $A$ of distinct replica indices and real-valued tests $f_\ell\in C(S)$, $\ell\in A$, the multioverlap
\begin{equation}\label{eq:multidef}
 R_{A,\boldsymbol f}
 =\lim_{I\to\infty}\frac1I\sum_{i=1}^I
                   \prod_{\ell\in A} f_\ell(X_i^\ell)
   =\int_0^1\prod_{\ell\in A}m_\ell(v)(f_\ell)\,dv.
   \end{equation}
The second equality follows from the conditional law of large numbers over sites.

\paragraph{The Franz--De Sanctis identities.} Let $J$ be a finite set of sites and write $X_J^\ell=(X_i^\ell)_{i\in J}$. For bounded Borel functions $\varphi,g$ on $S^J$ with $\inf g>0$, and a bounded Borel function $F$ of the first $n$ replicas on finitely many sites disjoint from $J$, the Franz--De Sanctis identity is
\begin{equation*}
 \E\frac{\br{F\,\varphi(X_J^1)\prod_{\ell=1}^n g(X_J^\ell)}}
             {\br{g(X_J)}^n}
 =\E\br F\,\E\frac{\br{\varphi(X_J)g(X_J)}}{\br{g(X_J)}} .
 \tag{FdS}\label{eq:fds}
\end{equation*}
Here $X_J$ without a replica index denotes a single draw. We call $J$ the \emph{fresh sites}, the factor $g$ the \emph{tilt}, since it acts as a change of density for the Gibbs measure of each replica, and $\varphi$ the \emph{observable} evaluated on the \emph{tagged replica~1.}

We require \eqref{eq:fds} for every $n\ge1$ and all such choices of $J,F,\varphi,g$. In Appendix~\ref{sec:pert} we will prove that these identities hold for subsequential spin limits under a local perturbation with a vanishing cost per spin, assuming the mild concentration condition \eqref{eq:concentration} on the perturbed log partition function. The concentration hypothesis holds, in particular, for the usual Gaussian mixed $p$-spin Hamiltonians and Poisson diluted Hamiltonians with square-integrable clause bounds. We will show below that differentiation of the FdS identities at $g=1$ gives the spin Ghirlanda--Guerra identities \eqref{eq:jointgg}. 

\paragraph{The \MP\ trials and main result.} Given an integer $r\ge 0,$ a finite-depth M\'ezard--Parisi (MP) trial is defined on the tree $\mathcal A_r=\bigcup_{j=0}^r\N^j$, where $\N^0=\{*\}$ is its root. Write $\alpha|j$ for the ancestor of a leaf $\alpha\in \N^r$ at depth $j$, $\beta\preceq\alpha$ when $\beta$ is on the path from the root to $\alpha$, and $\alpha\wedge\beta$ for the depth of the last common ancestor. Choose a measurable function $h\colon [0,1]^{r+1}\to\cP(S)$ and, when $r\ge 1,$ choose deterministic parameters
$$0<\zeta_0<\cdots<\zeta_{r-1}<1.$$  
Let $(V_\alpha)_{\alpha\in\N^r}$ be the weights of the Ruelle probability cascade (RPC) \cite{Ruelle,SK} with the parameters $\zeta$ above. When $r=0$, the cascade is trivial with $V_*=1$. Independently of the RPC, take iid uniform variables $Z_\beta^i$ at all sites $i\geq 1$ and vertices $\beta\in \mathcal A_r$ of the tree. We define the pure state magnetization at site $i$ in leaf $\alpha$ by
\begin{equation}\label{eq:trial}
 m_\alpha^i=h(Z_*^i,Z_{\alpha|1}^i,\ldots,Z_{\alpha|r}^i)
                   \ \in\ \cP(S).
\end{equation}
We then generate a spin array $X_i^\ell$ as follows. Given the weights, each replica $\ell$ chooses a leaf $\alpha_\ell\in\N^r$ independently with probabilities $(V_\alpha)$. Given the chosen leaves and the magnetizations \eqref{eq:trial}, the spins $X_i^\ell$ are sampled independently over all pairs $(i,\ell)$ with law $m_{\alpha_\ell}^i$. We write $\cT_S$ for the class of spin laws obtained in this way. The triple $(r,\zeta,h)$ can be viewed as the functional order parameters on one such MP trial.

For prescribed leaves $(\alpha_\ell)_{\ell\in A}$, the multioverlap in \eqref{eq:multidef} is $\E_Z\prod_{\ell\in A} m_{\alpha_\ell}^1(f_\ell)$, where the expectation is over the uniform random variables $Z$ at one site. For fixed tests $f_\ell$ this is a deterministic function of $(\alpha_\ell\wedge\alpha_{\ell'})_{\ell,\ell'\in A}$, since any two tuples with the same genealogy are related by a permutation of the tree. This is the \emph{reproducibility} we mentioned above on the internal tree. 

\begin{theorem}[Structure of the spin distribution]\label{thm:main}
Let $S$ be a compact metric space. A separately exchangeable $S$-valued spin array satisfies \eqref{eq:fds} if and only if its law belongs to the weak closure of the \MP\ trials $\cT_S$. More precisely, for every such law there is a sequence $T_j\in\cT_S$ for which, on every finite rectangle of $k$ replicas and $I$ sites,
\begin{equation}\label{eq:weakgoal}
 \cL_{T_j}\big((X_i^\ell)_{i\le I,\,\ell\le k}\big)
 \ \Longrightarrow\
 \cL_G\big((X_i^\ell)_{i\le I,\,\ell\le k}\big).
\end{equation}
If $S$ is finite, the convergence on each rectangle is in total variation. Along the same sequence the joint law of any finite collection of multioverlaps \eqref{eq:multidef} converges.
\end{theorem}

The depths and parameters may vary along the approximating sequence. The converse fact that the MP trials above satisfy the FdS identities is a consequence of the standard change of density property of the RPC; see, for example, Theorem 4.4 in \cite{SK}. The identities extend to weak limits by Lemma~\ref{lem:pol} below, which rewrites these identities in the form of identities for finite spin tests, similar to the standard form of the Ghirlanda--Guerra identities. Therefore, only one direction of the theorem requires proof.

\subsection{Outline of the proof}
Given any finite block of spins $X_i^\ell$, with $\ell\le k$ and $i\le I$, and any finite collection of test functions in $C(S)$ containing $1$, the proof constructs an explicit MP trial that approximates, to any prescribed tolerance $\varepsilon>0$, all the joint moments of the form
$$
 \E \prod_{\ell\le k,\,i\le I} f_{\ell i}(X_i^\ell),
$$
where the $f_{\ell i}$ come from the given collection. Since $S$ is compact, approximating these moments on every finite block is enough to obtain the weak approximation in Theorem~\ref{thm:main}.

Given the spin space $S_0=S$, define recursively $S_{j+1}=\cP(S_j)$, the space of probability measures on $S_j$. The magnetization fields generated by the function $h\colon[0,1]^{r+1}\to\cP(S)$ in \eqref{eq:trial} can equivalently be generated by a tower of distributions with root values in $S_{r+1}$. At depth $j+1$, the uniform variable $Z_{\alpha|j+1}^i$ is used to sample an element of $S_{r-j}$ from the distribution in $S_{r-j+1}=\cP(S_{r-j})$ at its parent vertex. Thus, once the cascade parameters are fixed, an MP trial can be encoded by a function $p\colon[0,1]\to S_{r+1}$ giving the root value $p(Z_*^i)$ at site $i$. This sampling is independent across sites, and all the vertex uniforms at site $i$ can be encoded by a single uniform site variable $v_i$.

The proof constructs the tree and \MP\ trial by successive cuts. We start with the asymptotic Gibbs measure $G$, from which we sample magnetization profiles $m\colon[0,1]\to\cP(S)$. In Section~\ref{sec:cluster}, we define a generalized overlap on these profiles using a family of test functions in the unit ball of $C(S)$ that determine probability measures, and then use the Ghirlanda--Guerra identities (which follow from the FdS identities) to describe their ultrametric geometry. The synchronization mechanism of~\cite{Sync} expresses the overlap for each test function in this family as a deterministic function of the combined overlap. Ultrametricity is then used to cut the support of the Gibbs measure into a nested family of clusters, and the GG identities are used again to obtain hierarchical exchangeability of the spins sampled within the clusters and their independence from the cluster weights. All of these results are standard once the overlap is defined, and one reason we describe them in detail is to give the reader time to get used to the notation.

In the last part of Section~\ref{sec:cluster}, we define the key objects called the cluster fields. The field of a cluster is the unique point of smallest self-overlap in its closed convex hull. These fields can be viewed as the ancestor states at the various levels of the tree. We describe their overlaps with the magnetization profiles, both within a cluster and across different clusters, and show that the values of the cluster fields at the sampled sites can be recovered from the original array of spins. In Section~\ref{sec:replace}, we show what happens to the spin moments $\E\prod_{\ell\le k,\,i\le I}f_{\ell i}(X_i^\ell)$ when we replace averaging with respect to $m_\ell(v_i)$ by averaging with respect to $Y_C(v_i)$, the field of the cluster $C$ of replica $\ell$ at the same site. Conditional on the replicas visiting distinct clusters, this replacement is exact. When several replicas visit the same cluster, we control the error by how far their profiles are from the cluster field on the chosen tests. We use this important estimate later on to control the error of approximation by the constructed MP trial.

In Section~\ref{sec:descend}, we make a crucial recursive step. At a cut with more than one cluster, the array of cluster fields $(Y_i^\gamma)_{i,\gamma\ge1}$, with one spin row per cluster, is separately exchangeable in the clusters and the sites, so it has its own directing (Gibbs) measure. We view its entries as new spins taking values in $\cP(S)$, and prove that the Franz--De Sanctis identities transfer to this array. Since $\cP(S)$ is again a compact metric space, we can iterate the construction, passing from spins in $S_j$ to spins in $S_{j+1}=\cP(S_j)$ at the next step. Another crucial feature of the proof is that treating cluster fields $Y_i^\gamma\in \cP(S)$ as new spins allows us to apply new test functions to define their own overlaps at the next step. In particular, these new overlaps can approximate multioverlaps from the previous level, so each step allows us to reveal information invisible to the original physical overlaps.

In Section~\ref{sec:stop}, we choose the cuts in the above recursion carefully. On the one hand, we want the clusters at each step to be small enough so that the error is small when in the above spin moments the averaging with respect to magnetization profile is replaced by averaging with respect to its cluster field. On the other hand, we take the lowest admissible threshold, giving the largest clusters allowed by the error bound. This choice is what allows us to prove that the procedure reaches a single cluster after finitely many cuts, say $r+1$. At this final cut, the one-site law of the cluster field is the same for almost every realization of the Gibbs measure. Its row can therefore be represented in law as $(p(Z_*^i))_{i\ge1}$ for a deterministic profile $p\colon[0,1]\to S_{r+1}$. Together with the recursive cut parameters, this gives our main target, the MP trial.

This trial is defined in Section~\ref{sec:recon}, where we also show that the spin array it generates is close to the original spin array in the sense that all the spin moments above are close. Letting the blocks and the collections of tests grow and the tolerance tend to zero completes the proof of the approximation in Theorem~\ref{thm:main}.

Finally, in Appendix~\ref{sec:pert}, we show how a small perturbation yields the FdS identities for spin limits under a mild concentration assumption on the free energy that holds in typical spin glass models.

\section{The profile overlaps and cluster fields}\label{sec:cluster}

We start by defining the operation that will be repeated. If the spin takes values in $S$, the field carried by a cluster takes values in $\cP(S)$, the space of probability measures on $S$. Thus even for Ising spins the second step naturally has a compact spin space. We give the argument once for compact metric $S$, always taking the weak topology on $\cP(S)$.

\subsection{The profile overlap and its geometry}

Let $X=(X_i^\ell)_{i,\ell\ge1}$ be a separately exchangeable array with values in a compact metric space $S$, and suppose that $X$ satisfies \eqref{eq:fds}. In the Aldous--Hoover representation of Section~\ref{sec:results}, $G$ is a random probability measure on the space $\mathcal M(S)$ of measurable profiles $m\colon[0,1]\to\cP(S)$, $m_\ell$ are independent replicas from $G$, the sites $v_i$ are iid uniform on $[0,1]$, and the spins $X_i^\ell$ are independent with laws $m_\ell(v_i)$. For real $f\in C(S)$ and $\mu\in\cP(S)$, recall the notation $\mu(f)=\int_S f(s)\,\mu(ds)$ in \eqref{eq:muf}. In this section, for $m(v)\in \cP(S),$ instead of $m(v)(f),$ we will write 
$$
m_f(v)=\int_S f(s)\,m(v)(ds)
$$ 
to emphasize the dependence on $v.$ Notice that $m_f(v_i)$ is the spin average of $f(X_i)$ with respect to its magnetization $m(v_i)$. For the test function $f\in C(S)$, we define the overlap of two profiles $m,m'$ by
$$
 Q_f(m,m')=\int_0^1 m_f(v)m'_f(v)\,dv .
$$

Next, we choose a finite or countable family $\Phi=(\phi_j)_j$ of test functions in the unit ball of $C(S)$ that determines probability measures on $S$, and weights $w_j>0$ with $\sum_j w_j=1$. One may take a countable dense family containing any prescribed finite list of tests in the unit ball. The overlap between two profiles $m,m'$ is defined by
\begin{equation}\label{eq:Q}
 Q(m,m')=\sum_j w_j Q_{\phi_j}(m,m').
\end{equation}
If we define a two-spin observable
$$
 k(s,s')=\sum_j w_j\phi_j(s)\phi_j(s'),\qquad s,s'\in S,
$$
we can also write this overlap as
\begin{equation}\label{eq:empiricalQ}
\begin{aligned}
 Q(m,m')
 &=\int_0^1\!\int_{S^2} k(s,s')\,m(v)(ds)\,m'(v)(ds')\,dv
\\
&=\lim_{N\to\infty}\frac1N\sum_{i=1}^N
                    k(X_{i},X_{i}^{\prime})
                    \qquad\text{almost surely},
\end{aligned}                    
\end{equation}
where $X_i$ and $X_{i}^{\prime}$ are independent spins drawn from the distributions $m(v_i)$ and $m'(v_i).$ The same formula with $f(s)f(s')$ in place of $k(s,s')$ recovers $Q_f(m,m')$. 

To express $Q$ as an inner product on a Hilbert space, first map a one-site law $\mu\in\cP(S)$ to
$$
 e(\mu)=\biggl(\sqrt{w_j}\int_S\phi_j(t)\,\mu(dt)\biggr)_j\in\ell^2 .
$$
The map $e$ is affine, and it is injective because $\Phi$ determines probability measures. Weak convergence gives convergence in every coordinate, and the squared norm of the tail after coordinate $h$ is bounded uniformly by $\sum_{j>h}w_j$. Thus $e$ is continuous. By compactness of $\cP(S)$, it is a homeomorphism onto the compact convex set $e(\cP(S))$.

For a profile $m$, write $\iota m$ for its image in $H=L^2([0,1],dv;\ell^2)$, that is, $(\iota m)(v)=e(m(v)).$ Thus, the above overlap can be written as
\begin{equation}\label{eq:profileembedding}
 Q(m,m')=\left\langle\iota m,\iota m'\right\rangle_H .
\end{equation}
We equip the space of profiles $\mathcal M(S)$ with the metric
\begin{equation}\label{eq:profiledQ}
 \begin{aligned}
 d_Q(m,m')^2
   &:=\sum_j w_j\|m_{\phi_j}-m'_{\phi_j}\|_2^2
     =\|\iota m-\iota m'\|_H^2\\
   &=Q(m,m)+Q(m',m')-2Q(m,m'),
 \end{aligned}
\end{equation}
where $\|\cdot\|_2$ is the norm in $L^2([0,1],dv)$. The map $\iota$ is an affine isometry onto the closed subset of $H$ consisting of functions that take values in $e(\cP(S))$ almost everywhere. The following lemma records that the overlaps satisfy the Ghirlanda--Guerra identities and then recalls their various consequences.
\begin{lemma}[Spin identities and geometry of the overlap]\label{lem:sync}
Write $\boldsymbol Q_{ab}=(Q_{\phi_j}(m_a,m_b))_j$ for $a\ne b$, $K_0=\supp\cL(Q(m_1,m_2))$, and $q_*=\max K_0$.
\begin{enumerate}
\item[\textup{(i)}] \emph{Spin Ghirlanda--Guerra identities.} For every $n\ge1$, every bounded measurable function $F$ of the first $n$ full spin rows, and every bounded Borel function $\psi$ on $\prod_j[-1,1]$,
\begin{equation}\label{eq:jointgg}
 n\,\E[F\psi(\boldsymbol Q_{1,n+1})]
 =\E F\,\E\psi(\boldsymbol Q_{12})
    +\sum_{\ell=2}^n\E[F\psi(\boldsymbol Q_{1\ell})].
\end{equation}

\item[\textup{(ii)}] \emph{Geometry of the cuts.} Almost surely $Q(m,m)=q_*$ for every $m\in\supp G$, and
$$
 Q(m,m'')\ge\min\{Q(m,m'),Q(m',m'')\},
 \qquad m,m',m''\in\supp G.
$$
For $m,m'\in\supp G$,
\begin{equation}\label{eq:cutdistance}
 d_Q(m,m')^2
 =\sum_j w_j\|m_{\phi_j}-m'_{\phi_j}\|_2^2
 =2\bigl(q_*-Q(m,m')\bigr).
\end{equation}
Thus, for $\tau\le q_*$, the $\tau$-cluster $\{m' : Q(m,m')\geq \tau\}$ of $m$ is the closed $d_Q$-ball in $\supp G$ of radius $\sqrt{2(q_*-\tau)}$ about $m$. Within such a cluster, $w_j\|m_{\phi_j}-m'_{\phi_j}\|_2^2\le 2(q_*-\tau)$ for every $j$.

\item[\textup{(iii)}] \emph{Synchronization of the coordinate overlaps.} For each $f=\phi_j$ there is a deterministic nondecreasing $1/w_j$-Lipschitz function $L_f:K_0\to\R$ such that, almost surely, for all $m,m'\in\supp G$,
\begin{equation}\label{eq:sync}
 Q_f(m,m')=L_f(Q(m,m')),\qquad
 \|m_f\|_2^2=L_f(q_*).
\end{equation}
\end{enumerate}
\end{lemma}

\begin{proof}
First take $F$ depending on finitely many sites. Given $\phi_{j_1},\ldots,\phi_{j_p}\in\Phi$, consider the function $B(s_1,\ldots,s_p)=\prod_{r=1}^p\phi_{j_r}(s_r)$ of $p$ spins. Choose distinct sites $i_1,\ldots,i_p$ outside those of $F$ and write $B_\ell=B(X_{i_1}^\ell,\ldots,X_{i_p}^\ell)$. Substituting $g=1+tB$ and $\varphi=B/g$ in \eqref{eq:fds} and differentiating at $t=0$ gives
$$
 n\,\E[F B_1 B_{n+1}]
 =\E F\,\E[B_1 B_2]+\sum_{\ell=2}^n\E[F B_1 B_\ell].
$$
Conditional on the profiles, averaging over the sites $i_1,\ldots,i_p$ and their spins replaces $B_1B_\ell$, for $\ell\ne1$, by $\prod_{r=1}^p Q_{\phi_{j_r}}(m_1,m_\ell)$. This proves \eqref{eq:jointgg} for every coordinate monomial, including repeated coordinates. The coordinate polynomials generate the product Borel sigma-field, so a monotone class argument gives all bounded Borel $\psi$. The same argument on the first $n$ spin rows extends the identity from cylinder tests $F$ to all the stated tests.

By \eqref{eq:empiricalQ}, $F$ in \eqref{eq:jointgg} may depend on all off-diagonal overlaps of the first $n$ replicas. Taking $\psi((s_j)_j)=h(\sum_j w_js_j)$ gives the scalar Ghirlanda--Guerra identities for $Q$. By \eqref{eq:profileembedding}, this is the Gram array of the samples $\iota m_\ell$ from the image measure $\iota_\#G$ on $H$. Applied to this measure, the sphere theorem \cite[Ch.~2]{SK} gives $Q(m,m)=\|\iota m\|_H^2=q_*$ for every $m\in\supp G$, and the ultrametricity theorem \cite{Ultra} gives the inequality in \textup{(ii)}. Expanding $d_Q(m,m')^2$ in coordinates and using the common self-overlap gives \eqref{eq:cutdistance}.

Finally fix $j$ and set $\Gamma_{ab}=w_jQ_{\phi_j}(m_a,m_b)$ and $\Lambda_{ab}=\sum_{h\ne j}w_hQ_{\phi_h}(m_a,m_b)$ for all $a,b$. These are Gram arrays with sum $(Q(m_a,m_b))_{a,b}$. Their off-diagonal entries satisfy the joint Ghirlanda--Guerra identities by \eqref{eq:jointgg}, and the scalar sphere theorem applied to each gives deterministic diagonals. We can apply the synchronization mechanism in \cite[Lemma~10]{Sync} to the block array $\operatorname{diag}(\Gamma_{ab},\Lambda_{ab})$ with the two coordinate vectors. Its trace is $Q(m_a,m_b)$, so $\Gamma_{ab}=h_j(Q(m_a,m_b))$ for a deterministic nondecreasing $1$-Lipschitz function $h_j$. Set $L_{\phi_j}=h_j/w_j$ on $K_0$. Almost surely the relation holds for $G^{\otimes2}$-almost every pair. Since $K_0$ is closed and both overlaps and $L_{\phi_j}$ are continuous on their domains, it holds throughout $(\supp G)^2$. Taking $m'=m$ gives the diagonal identity in \eqref{eq:sync}. Countability gives the conclusion simultaneously for all $j$.
\end{proof}

\subsection{Cluster weights and hierarchical exchangeability}

Next, we record another consequence of the Ghirlanda--Guerra identities, namely, the hierarchical exchangeability of spins along the nested clusters. For $\tau\le q_*$, let $x(\tau)=\Prb(Q(m_1,m_2)<\tau).$ Take $r$ and cut heights $\tau_1<\cdots<\tau_r\le q_*$ such that $0<x(\tau_1)<\cdots<x(\tau_r)<1.$
By ultrametricity, the equivalence classes of $Q(m,m')\ge \tau_j$ form a sequence of nested partitions of $\supp G$. We index the clusters by the tree $\mathcal A_r=\bigcup_{j=0}^r\N^j$. Its root is $C_*=\supp G$. For $0\le j<r$, the children $C_{\beta 1},C_{\beta 2},\ldots$ of a depth-$j$ cluster $C_\beta$ are its positive-mass subclusters at height $\tau_{j+1}$, listed in decreasing order of mass. The Ghirlanda--Guerra identities imply that the weights $V_\beta=G(C_\beta)$, $\beta\in\mathcal A_r$, have the joint law of the Ruelle probability cascade with parameters $x(\tau_1),\ldots,x(\tau_r)$ in this ordering \cite[Ch.~2]{SK}. In particular, at a single cut $\tau$ with $x=x(\tau)\in(0,1)$, the ranked weights have law $\PD(x,0)$. For $x=0$ there is a single cluster of mass one.

Given $G$, draw independent profiles $m^{\alpha,\ell}$ within top clusters with law $G_\alpha=G(\,\cdot\,\mid C_\alpha)$, for $\alpha\in\N^r$ and $\ell\ge1$. Independently choose iid\ uniform sites $v_i$, common to all profiles. Given the profiles and sites, sample the spins $X_i^{\alpha,\ell}$ independently with laws $m^{\alpha,\ell}(v_i)$.

\begin{lemma}[Hierarchical exchangeability]\label{lem:marked}
The array $(X_i^{\alpha,\ell})_{\alpha,i,\ell}$ is independent of the cluster weights $(V_\beta)_{\beta\in\mathcal A_r}$. Its law is invariant under permutations of the leaves preserving all depths $\alpha\wedge\alpha'$, under a common permutation of the sites, and under separate permutations of the replica indices $\ell$ in each leaf.
\end{lemma}

\begin{proof}
For Ising spins, independence and hierarchical exchangeability are Theorem~1 of \cite{HEPS}. The proof of \cite[Theorem~B.3]{MP-Potts}, given there for finite spin spaces, applies equally to compact $S$ under \eqref{eq:jointgg}. For a representation of such arrays, see \cite{AP}.
\end{proof}

We will also use the following sampling rule for the clusters visited by successive replicas drawn from $G$. Let $\mathcal F_n=\sigma(X_i^\ell:i\ge1,\,1\le\ell\le n)$ be the sigma-field generated by the spin rows of the first $n$ replicas. Their overlaps $Q_{ab}=Q(m_a,m_b)$ are $\mathcal F_n$-measurable and determine the partition of $\{1,\ldots,n\}$ at each cut. For $a\le n$, let $d_a(\tau)$ be the number of these replicas in the $\tau$-cluster of replica $a$, including $a$ itself. Applying \eqref{eq:jointgg} at the threshold $\tau$ gives
$$
 \Prb(Q_{a,n+1}\ge \tau\mid\mathcal F_n)
 =\frac{1-x(\tau)+\sum_{b\le n,\,b\ne a}\ind_{\{Q_{ab}\ge \tau\}}}{n}
 =\frac{d_a(\tau)-x(\tau)}{n}.
$$

Consider two successive levels with parameters $x<y$, taking $x=0$ at the root. Let $C$ be the cluster of replica $a$ at the first level, and enumerate its occupied children $D_1,\ldots,D_c$ in order of first visit. Write $d_k$ for the number of replicas in $D_k$ and $d=\sum_{k=1}^c d_k$ for the number in $C$. Given $\mathcal F_n$, the probability that the next replica enters $C$ is $(d-x)/n$, which equals one at the root. Taking the first replica in $D_k$ as representative gives entry probability $(d_k-y)/n$ for that child. Subtracting the sum of these probabilities from $(d-x)/n$ gives $(cy-x)/n$ for entry into an unvisited child of $C$. Conditioning further on $m_{n+1}\in C$ gives
\begin{equation}\label{eq:seating}
 \begin{aligned}
 \Prb(m_{n+1}\in D_k\mid\mathcal F_n,\,m_{n+1}\in C)
   &=\frac{d_k-y}{d-x},\qquad 1\le k\le c,\\
 \Prb\Bigl(m_{n+1}\notin\bigcup_{k=1}^c D_k
           \,\Bigm|\,\mathcal F_n,\,m_{n+1}\in C\Bigr)
   &=\frac{cy-x}{d-x}.
 \end{aligned}
\end{equation}

\subsection{The cluster fields}\label{sec:clusfld}

Fix a cut $\tau$ with $x=\Prb(Q<\tau)<1$, where $Q=Q(m_1,m_2)$. For a positive-mass $\tau$-cluster $C$, write $G_C=G(\,\cdot\mid C)$ and let $K_C$ be the closed convex hull of $\supp G_C$ in $\mathcal M(S)$. Explicitly, $K_C$ is the $d_Q$-closure of the profiles $v\mapsto\sum_{k=1}^M\lambda_k m_k(v)$ with $m_k\in\supp G_C$, $\lambda_k\ge0$, and $\sum_{k=1}^M\lambda_k=1$.

\begin{definition}[Cluster field]\label{def:field}
The cluster field $Y_C\colon[0,1]\to\cP(S)$ is the profile in $K_C$ of least self-overlap,
\begin{equation}\label{eq:projection}
 Y_C=\underset{p\in K_C}{\operatorname{arg\,min}}\;Q(p,p).
\end{equation}
\end{definition}
The minimizer exists and is unique up to equality almost everywhere. Indeed, given the Hilbert space embedding in \eqref{eq:profileembedding}, $\iota(K_C)$ is the closed convex hull of $\iota(\supp G_C)$ in $H$, since $\iota$ is an affine isometry with closed image. Since $Q(p,p)=\|\iota p\|_H^2$, the Hilbert projection theorem gives $\iota Y_C$ as the unique point of $\iota(K_C)$ closest to zero. As for any profile, for $f\in C(S)$ we write
$$
 Y_{C,f}(v)=\int_S f(t)\,Y_C(v)(dt).
$$
Reweighting $G_C$ by a strictly positive density preserves its support and hence both $K_C$ and $Y_C$, so the cluster fields will not be affected by tilts in the FdS identities.

Let us note that the definition of $Y_C$ implies that
\begin{equation}
Q(p,Y_C)\ge Q(Y_C,Y_C) \quad \mbox{for}\quad p\in K_C.
\label{eq:defcomp}
\end{equation}
Indeed, if we let $p_t=(1-t)Y_C+tp\in K_C$ for $0\le t\le1$ then, by \eqref{eq:projection}, the right derivative of $Q(p_t,p_t)$ at zero is nonnegative, which yields the inequality.

Write
\begin{equation}\label{eq:ab}
 a=\inf\supp\cL(Q\mid Q\ge \tau),\qquad
 b=\sup\supp\cL(Q\mid Q<\tau)\quad\text{if }x>0.
\end{equation}
Thus $a$ is the lower endpoint of the overlaps within a cluster. When $x>0$, the overlaps between distinct clusters have upper endpoint $b$, with $b\le \tau\le a$. As before, $(\cdot,\cdot)_2$ and $\|\cdot\|_2$ denote the inner product and norm in $L^2([0,1],dv)$.

\begin{lemma}[Geometry of the cluster field]\label{lem:projection}
Fix a cut $\tau$ with $x=\Prb(Q<\tau)<1$, and let $a=\inf\supp\cL(Q\mid Q\ge\tau)$ as in \eqref{eq:ab}. Almost surely, every positive-mass $\tau$-cluster $C$ satisfies $Q(Y_C,Y_C)=a$. For every $m\in C$ and $f\in\Phi$, with $L_f$ as in \eqref{eq:sync},
\begin{equation}\label{eq:within}
 \|Y_{C,f}\|_2^2=(m_f,Y_{C,f})_2=L_f(a),\qquad
 \|m_f-Y_{C,f}\|_2^2=L_f(q_*)-L_f(a).
\end{equation}
For distinct positive-mass $\tau$-clusters $C,D$, every $m\in C$, $m'\in D$, and every $f\in\Phi$,
\begin{equation}\label{eq:across}
 (Y_{C,f},Y_{D,f})_2=L_f(Q(m,m')).
\end{equation}
\end{lemma}

The lemma gives $Q(Y_C,Y_C)=a$. To see that $Y_C$ also has overlap $a$ with every $m\in C$, observe that for each test $\phi_j$, the first identity in \eqref{eq:within} gives
$$
 (Y_{C,\phi_j},m_{\phi_j})_2
   =L_{\phi_j}(a)
   =\|Y_{C,\phi_j}\|_2^2 .
$$
Since $Q$ is the weighted sum of these $L^2$ inner products by \eqref{eq:Q}, we obtain
$$
 \begin{aligned}
 Q(Y_C,m)
   &=\sum_j w_j (Y_{C,\phi_j},m_{\phi_j})_2 \\
   &=\sum_j w_j \|Y_{C,\phi_j}\|_2^2
     =Q(Y_C,Y_C)=a .
 \end{aligned}
$$
By affinity and continuity in the second argument, the same equality holds for every $m\in K_C$. In particular, if $D\subseteq C$ is a cluster at a finer cut, then $Y_D\in K_D\subseteq K_C$, so $Q(Y_C,Y_D)=a$. In this sense $Y_C$ can be viewed as \emph{the common ancestor} profile of $C$ at overlap level $a$.

\begin{proof}[Proof of Lemma \ref{lem:projection}]
The support of $G_C$ is $C$. Indeed, $C$ is closed in $\supp G$, and if $\tau<q_*$, each $m\in C$ has the relative neighborhood $\{m'\in\supp G:Q(m,m')>\tau\}$ contained in $C$. At $\tau=q_*$ each class is a singleton. By \eqref{eq:ab} and continuity, $Q(m,m')\ge a$ on $C\times C$. Since $Q$ is affine in each argument, this bound extends to $K_C\times K_C$.

If $a=q_*$, then $d_Q(m,p)^2=2(q_*-Q(m,p))=0$ for $m,p\in C$. In this case $C$ consists of the single profile $Y_C$, and \eqref{eq:within} follows from \eqref{eq:sync}.

Suppose $a<q_*$ and let $\tau'\downarrow a$ in $(a,q_*)$ along a deterministic sequence. By the definition of $a$, $x<\Prb(Q<\tau')<1$, so the RPC at the finer cut $\tau'$ gives infinitely many positive-mass $\tau'$-clusters in $C$. Choose $m_1,\ldots,m_M$ from distinct such clusters and let $\bar m_M=M^{-1}\sum_{k=1}^M m_k \in K_C$ be their pointwise mixture. Their off-diagonal overlaps belong to $[a,\tau')$, and their self-overlaps equal $q_*$. By the definition of $Y_C$ and \eqref{eq:defcomp}, it follows that
\begin{equation}\label{eq:projM}
 \begin{aligned}
 a\le Q(Y_C,Y_C)&\le Q(\bar m_M,\bar m_M)
       \le \tau'+\frac{q_*-\tau'}{M},\\
 d_Q(\bar m_M,Y_C)^2
       &\le Q(\bar m_M,\bar m_M)-Q(Y_C,Y_C).
 \end{aligned}
\end{equation}
Letting $\tau'\downarrow a$ and $M\to\infty$ in \eqref{eq:projM} gives $Q(Y_C,Y_C)=a$ and $d_Q(\bar m_M,Y_C)\to0$.

For $f=\phi_j$ and $k\ne l$, by \eqref{eq:sync} and the monotonicity and Lipschitz bound for $L_f$,
$$
 0\le (m_{k,f},m_{l,f})_2-L_f(a)
   \le \frac{Q(m_k,m_l)-a}{w_j}
   \le \frac{\tau'-a}{w_j}.
$$
For a fixed $m\in C$ the same holds for $(m_f,m_{k,f})_2$ with at most one exception, since at most one $m_k$ lies in the $\tau'$-cluster of $m$. The exceptional terms are bounded by $L_f(q_*)$. As $\tau'\downarrow a$ and $M\to\infty$, continuity of $L_f$ therefore gives
$$
 \|\bar m_{M,f}\|_2^2\longrightarrow L_f(a),\qquad
 (m_f,\bar m_{M,f})_2\longrightarrow L_f(a).
$$
Since $w_j\|\bar m_{M,f}-Y_{C,f}\|_2^2\le d_Q(\bar m_M,Y_C)^2$, we have $\bar m_{M,f}\to Y_{C,f}$ in $L^2(dv)$. Together with $\|m_f\|_2^2=L_f(q_*)$, this proves \eqref{eq:within}.

For $m,p\in C$ and $m'\in D\ne C$ we have $Q(m,p)\ge \tau>Q(m,m')$, so ultrametricity gives $Q(p,m')=Q(m,m')$. Applying the same argument in $D$ shows that $Q$ is constant on $C\times D$. Hence $(m_f,m'_f)_2=L_f(Q(m,m'))$ is constant there as well. Taking pointwise mixtures in each argument preserves this value. Continuity then gives the same value on $K_C\times K_D$, in particular at $(Y_C,Y_D)$. This proves \eqref{eq:across}.
\end{proof}

\begin{lemma}[Recovering the fields from spins]\label{lem:observable}
Fix a cut $\tau\le q_*$ with $x(\tau)<1$. Let $I$ be a finite set of sites and $R$ an infinite set of sites disjoint from $I$. Given $G$, draw independent replicas $m_\ell\sim G$, and write $C_\tau(\ell)$ for the cluster containing $m_\ell$. Almost surely, the spins $(X_j^\ell)_{j\in I\cup R,\,\ell\ge1}$ determine
$$
 \left(m_\ell(v_i),Y_{C_\tau(\ell)}(v_i)\right)_{\ell\ge1,\,i\in I}.
$$

Now take the cuts $\tau_1<\cdots<\tau_r$ of Lemma~\ref{lem:marked} and index the clusters by ranking the children of each vertex by mass. Given $G$, draw independent replicas $m^{\alpha,\ell}$ with law $G(\,\cdot\mid C_\alpha)$ for every leaf $\alpha\in\N^r$ and $\ell\ge1$. Their spins at the sites in $I\cup R$ jointly determine
$$
 \bigl(m^{\alpha,\ell}(v_i)\bigr)_{\alpha\in\N^r,\,\ell\ge1,\,i\in I}
 \quad\text{and}\quad
 \bigl(Y_{C_\beta}(v_i)\bigr)_{\beta\in\mathcal A_r,\,i\in I},
$$
where $C_*=\supp G$ is the cluster at the trivial cut. Taken over all sites, these two arrays are jointly independent of the weights $(V_\beta)_{\beta\in\mathcal A_r}$. Their joint law is invariant under the tree, site, and within-leaf replica permutations of Lemma~\ref{lem:marked}.
\end{lemma}

\begin{proof}
By \eqref{eq:empiricalQ}, the spins on $R$ determine the overlaps of all pairs of distinct replicas. In particular, they determine which replicas visit the same cluster at any prescribed cut.

Fix a replica $\ell$, put $C=C_\tau(\ell)$, and fix $i\in I$. Each row provides only one spin at site $i$, so we will recover the two target laws by averaging spins at that site over suitable rows of the given array. To recover $m_\ell(v_i)$, we use rows whose profiles have overlap close to $q_*$ with $m_\ell$. To recover $Y_C(v_i)$ when $C$ contains more than one profile, we use one row from each of several distinct subclusters of $C$ at a finer cut. In both cases we can decide which rows to use from the overlaps on $R$, before looking at their spins at site $i$. We first give an estimate that applies to either choice. If $\ell_1,\ldots,\ell_M$ are the indices of the chosen rows, let
$$
 \widehat\mu_M^i=\frac1M\sum_{k=1}^M\delta_{X_i^{\ell_k}},
 \qquad
 \bar m_M(v)=\frac1M\sum_{k=1}^M m_{\ell_k}(v).
$$
Fix $f=\phi_j\in\Phi$. Given $G$, the profiles, the spins on $R$, and $v_i$, the variables $f(X_i^{\ell_k})$ are independent, with means $m_{\ell_k,f}(v_i)$ and absolute values at most one. Their average $\widehat\mu_M^i(f)$ therefore has conditional mean $\bar m_{M,f}(v_i)$ and conditional variance at most $1/M$. Since $v_i$ is uniform and independent of $G$, the profiles, and the selection, either target $p=m_\ell$ or $p=Y_C$ satisfies
$$
 \begin{aligned}
 \E\bigl|\widehat\mu_M^i(f)-p_f(v_i)\bigr|^2
 &\le \frac1M+\E\|\bar m_{M,f}-p_f\|_2^2
 \le \frac1M+\frac1{w_j}\E\,d_Q(\bar m_M,p)^2,
 \end{aligned}
$$
where the last inequality follows from \eqref{eq:profiledQ}.

To recover $m_\ell(v_i)$, select the first $M$ other replicas with overlap at least $q_*-M^{-1}$ with $m_\ell$. This neighborhood has positive $G$-mass because $m_\ell\in\supp G$, so almost surely there are infinitely many such replicas. By Jensen's inequality in each coordinate and \eqref{eq:cutdistance},
$$
 d_Q(\bar m_M,m_\ell)^2
 \le \frac1M\sum_{k=1}^M d_Q(m_{\ell_k},m_\ell)^2
 \le \frac2M .
$$

To recover $Y_C(v_i)$, let $a$ be the lower endpoint of the within-cluster overlaps in \eqref{eq:ab}. If $a=q_*$, then $C$ consists of the single profile $m_\ell=Y_C$, which the first selection already recovers at $v_i$. If $a<q_*$, for $M\ge2$ put $\tau'_M=a+(q_*-a)/M$. Since $x(\tau)<x(\tau'_M)<1$, the cascade law gives infinitely many positive-mass $\tau'_M$-subclusters in $C$. Among the replicas visiting $C$, select the first visits to $M$ distinct such subclusters. By \eqref{eq:projM},
$$
 d_Q(\bar m_M,Y_C)^2
 \le \tau'_M-a+\frac{q_*-\tau'_M}{M}
 \le \frac{2(q_*-a)}{M}.
$$

If we take $M=2^n$ for $n\ge1$, for either target and its corresponding selection, the mean-square errors are summable in $n$ for each fixed $f\in\Phi$. Thus $\widehat\mu_{2^n}^i(f)\to p_f(v_i)$ almost surely, simultaneously for all $f\in\Phi$ by countability. Since $S$ is compact and $\Phi$ determines probability measures, the empirical measures $\widehat\mu_{2^n}^i$ converge weakly to $p(v_i)$. Each empirical measure is determined by the spins on $R$ and at site $i$, so these spins also determine the limit. This holds simultaneously for all $\ell\ge1$ and $i\in I$.

Now fix a leaf $C_\alpha$. Given $G$, the profiles $(m^{\alpha,\ell})_{\ell\ge1}$ have the same law as the successive replicas of a Gibbs sample from $G$ that visit $C_\alpha$. Their spins on $I\cup R$ are $(X_s^{\alpha,\ell})_{s\in I\cup R,\,\ell\ge1}$. We can carry out both selections above using just these spin rows, so the preceding argument recovers each $m^{\alpha,\ell}(v_i)$ and the leaf field $Y_{C_\alpha}(v_i)$, for $i\in I$.

Now consider a vertex $\beta$ at depth $j<r$, taking $\tau_0=\min K_0$ at the root. Let $a$ be the lower endpoint in \eqref{eq:ab} for the cut $\tau_j$. Since $ \Prb(\tau_j\le Q<\tau_{j+1}) =x(\tau_{j+1})-x(\tau_j)>0, $ we have $a<\tau_{j+1}$. For all sufficiently large $M=2^n$, the auxiliary cut $a+(q_*-a)/M$ therefore lies between $\tau_j$ and $\tau_{j+1}$. Each positive-mass subcluster of $C_\beta$ at this cut is a union of descendant leaves, up to $G$-null sets. Thus, even if we take just the first sampled row from each descendant leaf, every such subcluster is represented. The overlaps on $R$ tell us which rows visit distinct subclusters, so we can select the required $M$ representatives and recover $Y_{C_\beta}(v_i)$ by the same averaging argument.

Finally, for each vertex $\beta$, let $X_\beta$ denote the spin rows sampled in all leaves descending from $\beta$. At each fixed depth, the same Borel function of $X_\beta$ recovers the field row $(Y_{C_\beta}(v_i))_{i\ge1}$. Let $\pi$ be any fixed relabelling obtained by permuting the leaves in a way that preserves the tree, permuting replicas within each leaf, and applying a common permutation to the sites. The reconstruction estimates hold for the permuted order of the rows and the permuted reserve of sites. Thus applying the reconstruction to the relabelled spins gives the correspondingly relabelled profile and field evaluations almost surely. By Lemma~\ref{lem:marked}, the spin array has the same law under $\pi$, so the two recovered arrays have the asserted joint symmetries. As measurable functions of the spin array, they are also jointly independent of the cluster weights.
\end{proof}

\subsection{Spin moments via cluster fields}\label{sec:replace}

Fix a cut $\tau\le q_*$ with $x=x(\tau)<1$, and let $a$ be the lower endpoint of the within-cluster overlaps in \eqref{eq:ab}. Write $C_\tau(\ell)$ for the $\tau$-cluster of replica $m_\ell$. Given the profiles and sites, averaging a product over the spin draws replaces each factor $f_{\ell i}(X_i^\ell)$ by $m_{\ell,f_{\ell i}}(v_i)$. At a single site, integrating the resulting product over $v_i$ gives the multioverlap in \eqref{eq:multidef}. We compare these profile means with the means $Y_{C_\tau(\ell),f_{\ell i}}(v_i)$ of the cluster fields. 

For $x>0$, list the positive-mass clusters $C_\gamma$, $\gamma\in\N$, in decreasing order of mass and put
\begin{equation}\label{eq:Yis}
 V_\gamma=G(C_\gamma),\qquad Y_i^\gamma=Y_{C_\gamma}(v_i).
\end{equation}
By Lemma~\ref{lem:observable}, the field array $Y$ is exchangeable in rows and sites separately and is independent of the weights $V$. Given $G$ and the sites, the labels of the clusters visited by the replicas are iid with probabilities $V_\gamma$. Their conditional law depends only on $V$, so the labels are independent of $Y$. For $x=0$ there is a single field row $Y_i^1=Y_{C_*}(v_i)$.

Let $O_n$ be the event that the first $n$ replicas visit distinct $\tau$-clusters. For $x>0$, after $k$ distinct visits the next replica visits a new cluster with probability $kx/k=x$ by \eqref{eq:seating}, so $\Prb(O_n)=x^{n-1}$. At every cut $O_1$ has probability one. Let us write 
$$
m(v)(f)=\int_S f(t)\,m(v)(dt),\qquad
Y(v)(f)=\int_S f(t)\,Y(v)(dt)
$$
using the notation \eqref{eq:muf}.

\begin{proposition}[Reconstruction on distinct clusters]\label{prop:cut-reconstruction}
Assume the Ghirlanda--Guerra identities \eqref{eq:jointgg}. For $n,I\ge1$ with $\Prb(O_n)>0$ and $f_{\ell i}\in C(S)$,
\begin{equation}\label{eq:recons}
 \E\!\left[\prod_{\ell\le n,\,i\le I} f_{\ell i}(X_i^\ell)
                  \,\middle|\,O_n\right]
     =\E\prod_{\ell\le n,\,i\le I}Y_i^\ell(f_{\ell i}).
\end{equation}
\end{proposition}

\begin{remark}
For one replica at one site, the proposition gives $\E f(X_1^1)=\E Y_1^1(f)$ for every $f\in C(S)$. Therefore, the one-spin laws $\mu=\cL(X_1^1)$ and $\mu'=\cL(Y_1^1)$ satisfy
\begin{equation}\label{eq:barymu}
 \mu(A)=\int_{\cP(S)}y(A)\,\mu'(dy),\qquad A\subseteq S\ \text{Borel}.
\end{equation}
Thus sampling $y$ with law $\mu'$ and then a spin with law $y$ recovers the original one-spin law.
\end{remark}

\begin{proof}[Proof of Proposition \ref{prop:cut-reconstruction}]
Both sides are multilinear in the tests and continuous in each factor for the uniform norm. Since $\Phi$ determines probability measures, the linear span of $\Phi\cup\{1\}$ is uniformly dense in $C(S)$. It therefore suffices to prove the identity for $f_{\ell i}\in\Phi\cup\{1\}$. At an entry with test $1$, both the sampled profile and its cluster field give the factor $1$, so we only need to carry out the replacement for $f\in\Phi$.

If $a=q_*$, then $m_\ell=Y_{C_\tau(\ell)}$ on every visit. Averaging over the spin draws therefore replaces each factor $f_{\ell i}(X_i^\ell)$ by $Y_{C_\tau(\ell)}(v_i)(f_{\ell i})$. On $O_n$ the visited cluster labels are distinct. Their sampling depends only on the cluster weights, and by Lemma~\ref{lem:observable} the field rows are exchangeable and independent of these weights. Hence
$$
 \cL\bigl((Y_{C_\tau(\ell)}(v_i))_{\ell\le n,\,i\le I}
          \,\bigm|\,O_n\bigr)
 =
 \cL\bigl((Y_i^\ell)_{\ell\le n,\,i\le I}\bigr),
$$
which gives the asserted identity. Now, suppose $a<q_*$.

\emph{Realizing the Gibbs sample.} Fix $a<\tau'<q_*$. Write $C_{\gamma k}$ for the $\tau'$-children of $C_\gamma$ in mass order, taking $C_1=C_*$ and $V_1=1$ at $x=0$. Since $x<x(\tau')<1$, every parent has infinitely many children. With $V_{\gamma k}=G(C_{\gamma k})$, we have
$$
 G(\,\cdot\mid C_\gamma)
    =\sum_{k\ge1}\frac{V_{\gamma k}}{V_\gamma}\,
                      G(\,\cdot\mid C_{\gamma k}).
$$
This means that, given $G$, we can generate the sequence 
$$
 W_\ell=(m_\ell(v_i),Y_{C_\tau(\ell)}(v_i))_{i}
$$
of replicas and their $\tau$-cluster fields for $\ell\geq 1$ by choosing a child $\tau'$-cluster with probabilities $V_{\gamma k}$, then sampling a new replica $p_{\gamma,k}^h$ from $G(\,\cdot\mid C_{\gamma k})$ at the $h$th visit to $C_{\gamma k}$, and taking  
$$
 Z_{\gamma,k}^h=(p_{\gamma,k}^h(v_i),Y_i^\gamma)_{i}.
$$
On the event $O_n$, the parent clusters are distinct, so each visit uses the first sample in its child. By Lemma~\ref{lem:observable}, the array $Z$ is independent of the cluster weights. Hence for every bounded measurable test $H$ of $n$ rows,
$$
 \begin{aligned}
 \E[H(W_1,\ldots,W_n)\mid O_n]
   &=\sum_{\substack{\gamma_1,\ldots,\gamma_n\\\text{distinct}}}\ \sum_{k_1,\ldots,k_n}
       \frac{\E\big[\prod_{\ell=1}^n V_{\gamma_\ell k_\ell}\big]}
            {\Prb(O_n)}\,
       \E H(Z_{\gamma_1,k_1}^1,\ldots,Z_{\gamma_n,k_n}^1)\\
   &=\E H(Z_{1,1}^1,\ldots,Z_{n,1}^1).
 \end{aligned}
$$
For the second equality, a tree permutation sends each $(\gamma_\ell,k_\ell)$ to $(\ell,1)$, and the conditional label probabilities sum to one. By the same symmetry, we can then send $(\ell,1)$ to $(\ell,k_\ell)$ for any $k_\ell$, so the above also equals $\E H(Z_{1,k_1}^1,\ldots,Z_{n,k_n}^1).$

After averaging the spin draws, 
\begin{align*}
 \E\!\left[\prod_{\ell\le n,\,i\le I} f_{\ell i}(X_i^\ell)
                  \,\middle|\,O_n\right]
   &  =
 \E\!\left[\prod_{\ell\le n,\,i\le I} m_{\ell}(v_i)(f_{\ell i})
                  \,\middle|\,O_n\right] 
 =
 \E\!\left[\prod_{\ell\le n,\,i\le I} p_{\ell,k_\ell}^1(v_i)(f_{\ell i})
                  \right].                     
\end{align*}

\emph{Averaging over the children.} We will now show that, averaging over $k_1,\ldots,k_n$, we can replace each $p_{\ell,k_\ell}^1$ by $Y_{C_\ell}$ in the last expectation. For a profile $p$ and $\boldsymbol v=(v_1,\ldots,v_I)$, let us write
\begin{equation}\label{eq:row-product}
 U_\ell(p)(\boldsymbol v)=\prod_{i=1}^I p(v_i)(f_{\ell i}).
\end{equation}
Averaging over the sites, we can write the last expectation above as
$$
 \E\int_{[0,1]^I}\prod_{\ell=1}^n
       U_\ell(p_{\ell,k_\ell}^1)(\boldsymbol v)\,d\boldsymbol v.
$$
Averaging it over $1\le k_1,\ldots,k_n\le M$ and denoting
$\bar U_\ell(\boldsymbol v) = \frac1M\sum_{k=1}^M
       U_\ell(p_{\ell,k}^1)(\boldsymbol v),$ we get
$$
 \E\!\left[\prod_{\ell\le n,\,i\le I}f_{\ell i}(X_i^\ell)
                  \,\middle|\,O_n\right]
 =\E\int_{[0,1]^I}\prod_{\ell=1}^n\bar U_\ell(\boldsymbol v)\,d\boldsymbol v.
$$
The right-hand side in \eqref{eq:recons} is 
$\E\int_{[0,1]^I}\prod_{\ell=1}^n U_\ell(Y_{C_\ell})(\boldsymbol v)\,d\boldsymbol v,$
so it remains to show that $\bar U_\ell$ is close to $U_\ell(Y_{C_\ell})$ in $L^2([0,1]^I)$ when $M$ is large and $\tau'$ is close to $a$. 

Write $(\cdot,\cdot)_{2,I}$ and $\|\cdot\|_{2,I}$ for the scalar product and norm in this space. For any two profiles $p,p'$, integrating separately in $v_1,\ldots,v_I$ gives
$$
 \begin{aligned}
 (U_\ell(p),U_\ell(p'))_{2,I}
 &=\int_{[0,1]^I}\prod_{i=1}^I
       p(v_i)(f_{\ell i})\,p'(v_i)(f_{\ell i})\,d\boldsymbol v\\
 &=\prod_{i=1}^I\int_0^1 p(v)(f_{\ell i})\,p'(v)(f_{\ell i})\,dv
   =\prod_{i=1}^I(p_{f_{\ell i}},p'_{f_{\ell i}})_2 .
 \end{aligned}
$$
Thus we only need the scalar products for individual sites computed in Lemmas~\ref{lem:sync} and~\ref{lem:projection}. With $L_1\equiv1$, let
$$
 H_\ell(q)=\prod_{i=1}^I L_{f_{\ell i}}(q),\qquad q\in K_0.
$$
If $p,p'\in C_\ell$, the $i$th scalar product equals $L_{f_{\ell i}}(Q(p,p'))$ by \eqref{eq:sync}, so
$$
 (U_\ell(p),U_\ell(p'))_{2,I}=H_\ell(Q(p,p')).
$$
To compute the mixed scalar product, recall that for $p\in C_\ell$ and each $i\le I$ we have, by \eqref{eq:within},
$$
 (p_{f_{\ell i}},Y_{C_\ell,f_{\ell i}})_2
 =\|Y_{C_\ell,f_{\ell i}}\|_2^2=L_{f_{\ell i}}(a).
$$
Taking the product over $i$ gives
$
 (U_\ell(p),U_\ell(Y_{C_\ell}))_{2,I}
 =\|U_\ell(Y_{C_\ell})\|_{2,I}^2=H_\ell(a).
$
In particular, averaging this last equality over $p=p_{\ell,k}^1$ gives $(\bar U_\ell,U_\ell(Y_{C_\ell}))_{2,I}=H_\ell(a)$. Expanding the square, we obtain
\begin{equation}\label{eq:row-mean}
 \begin{aligned}
 \|\bar U_\ell-U_\ell(Y_{C_\ell})\|_{2,I}^2
 &=\frac1{M^2}\sum_{k,k'=1}^M
    (U_\ell(p_{\ell,k}^1),U_\ell(p_{\ell,k'}^1))_{2,I}-H_\ell(a)\\
 &=\frac1{M^2}\sum_{k,k'=1}^M
    \bigl[H_\ell(Q(p_{\ell,k}^1,p_{\ell,k'}^1))-H_\ell(a)\bigr].
 \end{aligned}
\end{equation}
For $k=k'$ the overlap is $q_*$. Since $H_\ell(q_*)$ and $H_\ell(a)$ are squared norms of functions bounded in absolute value by one, the $M$ diagonal terms contribute $(H_\ell(q_*)-H_\ell(a))/M\le1/M$. For $k\ne k'$ the two profiles belong to the same parent $C_\ell$ but to distinct $\tau'$-children. Their overlap therefore belongs to $[a,\tau')$. By continuity of $H_\ell$ at $a$, the right-hand side of \eqref{eq:row-mean} tends to zero uniformly in the chosen profiles as $M\to\infty$ and $\tau'\downarrow a$. Since all the factors are bounded by one in absolute value, replacing them one at a time and applying Cauchy--Schwarz bounds the difference between the two sides of \eqref{eq:recons} by $\sum_{\ell=1}^n\E\|\bar U_\ell-U_\ell(Y_{C_\ell})\|_{2,I}$. This proves \eqref{eq:recons}.\end{proof}

Outside of the event $O_n,$ when more than one replica visits a cluster, the exact equality is replaced by the following error estimate. Let $\Pi_\tau$ be the partition of replica indices $\{1,\ldots,n\}$ induced by the clusters they visit, $C_\tau(1),\ldots,C_\tau(n)$. Fix a partition $\pi=\{B_1,\ldots,B_p\}$ of positive probability, with blocks ordered by first visit. Assign field row $b$ to all replicas in $B_b$. For $f_{\ell i}\in\Phi\cup\{1\}$, with $L_1\equiv1$, we have
\begin{equation}\label{eq:oneerror}
 \begin{aligned}
 &\left|\E\!\left[\prod_{\ell\le n,\,i\le I}f_{\ell i}(X_i^\ell)
                 \,\middle|\,\Pi_\tau=\pi\right]
       -\E\!\left[\prod_{b=1}^p\prod_{\ell\in B_b}\prod_{i=1}^I
                   Y_i^b(f_{\ell i})\right]\right|\\
 &\qquad\le \ind_{\{p<n\}}\,nI\max_{\ell,i}
                 \sqrt{L_{f_{\ell i}}(q_*)-L_{f_{\ell i}}(a)} .
 \end{aligned}
\end{equation}
For $p=n$ this is Proposition~\ref{prop:cut-reconstruction}. For $p<n$, the second expectation is the conditional moment of the visited fields given $\Pi_\tau=\pi$. Average the spin draws and telescope the two products. The sites are uniform and independent of the profiles and of $\Pi_\tau$, and all remaining factors have absolute value at most one. The error at entry $(\ell,i)$ is therefore at most
$$
 \|m_{\ell,f_{\ell i}}-Y_{C_\tau(\ell),f_{\ell i}}\|_2
    =\sqrt{L_{f_{\ell i}}(q_*)-L_{f_{\ell i}}(a)}
$$
by \eqref{eq:within}. Summing gives \eqref{eq:oneerror}.

\section{The Franz--De Sanctis identities for cluster fields}\label{sec:descend}

As before, fix $\tau\le q_*$ with $x=x(\tau)<1$. The array $Y=(Y_i^\gamma)$ of Section~\ref{sec:replace} has one row per $\tau$-cluster and takes values in $\cP(S)$. When $0<x<1$, it has infinitely many rows and is separately exchangeable. As in Section~\ref{sec:results}, the Aldous--Hoover representation gives the following description of its law. There is a random probability measure $\tilde G$ on measurable profiles $p\colon[0,1]\to\cP(\cP(S))$, identified up to equality almost everywhere. Given $\tilde G$, take independent replicas $p_\gamma\sim\tilde G$. Let $(\tilde v_i)$ be iid uniform sites on $[0,1]$, independent of $\tilde G$ and the profiles. Given the profiles and sites, the spins $Y_i^\gamma$ are independent with laws $p_\gamma(\tilde v_i)$. The following theorem allows us to apply the above construction to this new spin space.

\begin{theorem}[Transferring the Franz--De Sanctis identities]\label{thm:cut}
Suppose the $S$-valued array $X$ satisfies \eqref{eq:fds}. If $0<x<1$, the $\cP(S)$-valued array $Y$ in \eqref{eq:Yis} satisfies \eqref{eq:fds} with Gibbs averages taken under $\tilde G$. For all such tests on the new spin space, we have
\begin{equation}\label{eq:fdsY}
 \E\frac{\br{F\,\varphi(Y_J^1)\prod_{\gamma=1}^n g(Y_J^\gamma)}}
             {\br{g(Y_J)}^n}
 =\E\br F\,\E\frac{\br{\varphi(Y_J)g(Y_J)}}{\br{g(Y_J)}} .
\end{equation}
If $x=0$, write $\mu=\cL(Y_1^1)\in\cP(\cP(S))$ for the one-site law of the root field. Then
\begin{equation}\label{eq:dirzero}
 \cL(Y_1^1\mid G)=\int_0^1\delta_{Y_{C_*}(v)}\,dv
       =\mu \qquad\text{almost surely}.
\end{equation}
In particular, the entries $Y_i^1$ of the root field are iid with law $\mu$ also after averaging over $G$.
\end{theorem}

\begin{remark}
For $0<x<1$, the brackets in \eqref{eq:fdsY} average over the profiles and spin draws, with $\tilde G$ and the common sites $(\tilde v_i)$ fixed. Conditional on these, the rows $Y^\gamma=(Y_i^\gamma)_{i\ge1}$ are iid with common law $\nu$ on $\cP(S)^{\N}$ given by
\begin{equation}\label{eq:dirnu}
 \nu(dy)=\int \bigotimes_{i\ge1}p(\tilde v_i)(dy_i)\,\tilde G(dp).
\end{equation}
Thus $\nu$ is the de Finetti directing measure of the sequence $(Y^\gamma)_{\gamma\ge1}$. In particular, almost surely,
$$
 \nu=\lim_{N\to\infty}\frac1N\sum_{\gamma=1}^N\delta_{Y^\gamma}
$$
in the weak topology. This identifies $\nu$ as a function of the array in \eqref{eq:Yis} itself. Since the weights $V$ are independent of $Y$, they are also independent of the pair $(\nu,Y)$. By \eqref{eq:dirnu}, we can compute the brackets in \eqref{eq:fdsY} by integrating the rows independently against $\nu$.
\end{remark}

\subsection{Symmetric polarization of the identities}

In this section, we will rewrite FdS identities in an equivalent form for spin tests, similarly to the standard form of the Ghirlanda--Guerra identities. There are, in fact, several equivalent representations one can derive, but the symmetric version below will be particularly useful in the proof.

Let $I,J$ be disjoint finite sets of sites and write $X_I^\ell=(X_i^\ell)_{i\in I}$. Take bounded Borel tests $F$ on $(S^I)^n$ and $H$ on $(S^J)^m$, with $n,m\ge1$. The first position in each test uses replica $1$. A partial matching $P\subseteq\{2,\ldots,n\}\times\{2,\ldots,m\}$ specifies which other positions use the same replica. Each position in either block belongs to at most one pair of $P$.

Write $\E_P[FH]$ for the following expectation. Use replicas $1,\ldots,n$ for $F$. For every $(a,b)\in P$, use replica $a$ at position $b$ of $H$, and fill the remaining positions $b\ge2$ of $H$, if any, in order with replicas $n+1,n+2,\ldots, n+m-1-|P|$. 

\begin{lemma}[Symmetric polarization]\label{lem:pol}
The array satisfies \eqref{eq:fds} if and only if, for all such tests,
\begin{equation}\label{eq:polar}
 \sum_P c_{n,m,|P|}\,\E_P[FH]=\E F\,\E H,\qquad
 c_{n,m,j}=(-1)^j\frac{(n+m-2-j)!}{(n-1)!(m-1)!}.
\end{equation}
The sum is over all partial matchings, including the empty matching. It suffices to use continuous tests, and the identities are preserved under weak convergence of spin laws.
\end{lemma}

The coefficients satisfy $c_{n,m,j}=c_{m,n,j}$. Let $P^{\mathsf T}\subseteq\{2,\ldots,m\}\times\{2,\ldots,n\}$ be a partial matching obtained  by reversing every pair of $P$, i.e. if $(a,b)\in P$ then $(b,a)\in P^{\mathsf T}.$ Then, by replica symmetry, $\E_P[FH]=\E_{P^{\mathsf T}}[HF]$. For example, for $n=4, m=3,$ $P=\{(4,2)\}, P^{\mathsf T}=\{(2,4)\}$, we have
$$\E F(X_I^1, X_I^2, X_I^3, X_I^4) H(X_J^1, X_J^4, X_J^5)
=\E H(X_J^1, X_J^2, X_J^3) F(X_I^1, X_I^4, X_I^5, X_I^2).$$
Thus the two tests enter \eqref{eq:polar} symmetrically. 

\begin{proof}
First let us prove \eqref{eq:polar} with $H(z_1,\ldots,z_m)=\prod_{b=1}^m B_b(z_b)$, where each $z_b\in S^J$. In \eqref{eq:fds} take
$$
 g=g_{\boldsymbol t}=1+\sum_{b=2}^m t_b B_b,\qquad
 \varphi= \varphi_{\boldsymbol t}=B_1/g_{\boldsymbol t},
$$
for $\boldsymbol t$ near zero. Differentiate once in each $t_b$ and set $\boldsymbol t=0$. If $j$ derivatives act on numerator factors, they must act on distinct replicas in $\{2,\ldots,n\}$. Their assignments give precisely a matching $P$ of size $j$. The remaining $p=m-1-j$ derivatives act on $\br{g_{\boldsymbol t}(X_J)}^{-n}$, giving the coefficient $(-1)^p(n+p-1)!/(n-1)!$ and one new replica for each of these positions. On the right-hand side of \eqref{eq:fds} all $m-1$ derivatives act on the denominator, giving $(-1)^{m-1}(m-1)!$. Division by this factor gives \eqref{eq:polar} for product tests $H$. A monotone class argument extends the identity from product tests to bounded Borel $H$.

Conversely, scale $g$ by a positive constant so that $\|g-1\|_\infty<1$. Put $b=g-1$, $g_t=1+tb$, and hold $B_1=\varphi g$ fixed. With $B_2=\cdots=B_m=b$, \eqref{eq:polar} gives equality of the Taylor coefficients of order $m-1$ for the two sides of \eqref{eq:fds} with tilt $g_t$ and observable $B_1/g_t$. Moreover, the binomial series converge uniformly and absolutely at $t=1$, and the equality of the two sides at $t=1$ proves \eqref{eq:fds}.

Using continuous $F$ and $B_1,\ldots,B_m$ gives \eqref{eq:polar} for continuous product tests, which determine the finite signed measures on the two blocks. Hence \eqref{eq:polar} holds for all bounded Borel tests. Since for continuous $F,H$ each term in \eqref{eq:polar} is continuous in the spin law, the identities are preserved under weak convergence.
\end{proof}

\begin{remark}\label{rem:symm}
The way we will use the symmetry of the above representation of the FdS identities is as follows. In the above statement, the fact that each coordinate of $F$ and $H$ was in $S$ was not really used, and, for example, the coordinates in $H$ could take values in a different space $S'.$ This corresponds to \eqref{eq:fds} with the coordinates of $F$ taking values in $S$, and the coordinates of $\varphi$ and $g$ taking values in $S'.$ The fact that \eqref{eq:polar} is symmetric and the role of $F$ and $H$ can be interchanged implies that \eqref{eq:fds} also then holds with the coordinates of $F$ taking values in $S'$, and the coordinates of $\varphi$ and $g$ taking values in $S.$ Thus, the above symmetry of \eqref{eq:polar} translates to the symmetry in the type of coordinates used for the test $F$ and the observable and tilt $\varphi$ and $g$ in the original \eqref{eq:fds}.
\end{remark}

\subsection{Identities for visited cluster fields}

For a finite deterministic set $T$ of cut heights with $x(\tau)<1$ and $\tau\le q_*$ for $\tau\in T$, consider the array of replicas
\begin{equation}\label{eq:visited-array}
 Z_i^\ell=\bigl(X_i^\ell,(Y_{C_\tau(\ell)}(v_i))_{\tau\in T}\bigr)
             \ \in S\times\cP(S)^T,
\end{equation}
consisting of the original spins and the cluster fields of the replica for all cuts, evaluated at the sample site $v_i.$

\begin{lemma}\label{lem:visited-fds}
If $X$ satisfies \eqref{eq:fds}, then $Z$ satisfies \eqref{eq:fds} on $S\times\cP(S)^T$.
\end{lemma}
\begin{proof}
Let $A$ stand for either $X$ or $Z$. We first show that whenever \eqref{eq:fds} hold with $F$ being a function of $X$, and $\varphi$ and $g$ functions of $A$, then \eqref{eq:fds} also hold with $F$ being a function of $Z$. 

Fix a finite set $J$, a tilt $g(A_J)$ and an observable $\varphi(A_J^1)$. Given $G$ and the sites, let $\br{\,\cdot\,}_g$ denote independent sampling of the rows, each with density $g(A_J)/\br{g(A_J)}$ relative to its original law. Write $\mathbf X=(X_i^\ell)_{i\notin J,\,\ell\ge1}$. For every cylinder function $\Psi(\mathbf X)$, the identity reads in this notation as
\begin{equation}\label{eq:off-fresh}
 \E\br{\Psi(\mathbf X)\varphi(A_J^1)}_g
   =\E\br{\Psi(\mathbf X)}\,\E\br{\varphi(A_J)}_g .
\end{equation}
Both sides define finite signed measures on the spin array outside $J$. Agreement on cylinders gives \eqref{eq:off-fresh} for every bounded Borel $\Psi$.

For finite $I$ disjoint from $J$, Lemma~\ref{lem:observable} recovers $Z_I^1,\ldots,Z_I^n$ almost surely from $\mathbf X$, using a reservoir of sites outside $I\cup J$. To check the same recovery under the tilt, condition on $G$ and $(v_i)_{i\in J}$. The profiles are then iid with law proportional to
$$
 \E\bigl[g(A_J)\mid G,(v_i)_{i\in J},m\bigr]\,G(dm),
$$
where the expectation uses the original spin law at the fresh sites for profile $m$. The tilted profile law is equivalent to $G$, so the supports, the positive-mass subclusters at every cut used in the reconstruction and the fields are unchanged. The sites outside $J$ remain iid uniform and independent of the profiles, with the original conditional spin laws. Hence the selections and mean-square estimates of Lemma~\ref{lem:observable} apply unchanged.

In \eqref{eq:off-fresh} take $\Psi$ to be $F$ of the $n$ reconstructed rows \eqref{eq:visited-array} on $I$. Given $G$ and the sites, these visited fields depend only on the first $n$ replica profiles $m_\ell$, because knowing $m_\ell$ determines its clusters $C_\tau(\ell)$ and the cluster field profile $Y_{C_\tau(\ell)}.$ Thus, the left side becomes
$$
 \E\frac{\br{F(Z_I^1,\ldots,Z_I^n)\,\varphi(A_J^1)
                  \prod_{\ell=1}^n g(A_J^\ell)}}
              {\br{g(A_J)}^n}.
$$
This proves the asserted extension of the old test $F$ from $X$ to $Z$ coordinates.

Starting with the original FdS with $A=X$, we just proved that \eqref{eq:fds} holds with $F$ depending on $Z$ and $\varphi$ and $g$ depending on $X$. Remark~\ref{rem:symm} then implies that, by way of symmetric polarization, \eqref{eq:fds} holds with $F$ depending on $X$ and $\varphi$ and $g$ depending on $Z$. Applying the above argument with $A=Z$, we obtain full \eqref{eq:fds} for $Z$.
\end{proof}

\begin{corollary}[Site law along a sampled path]\label{cor:path-site-law}
Let $T$ be a finite set of cut heights $\tau\le q_*$ with $x(\tau)<1$. The random probability measure
$$
 \int_0^1\delta_{(Y_{C_\tau(1)}(v))_{\tau\in T}}\,dv
       \quad\text{on }\cP(S)^T
$$
is almost surely deterministic. In other words, at a common uniform site, the joint law of the cluster fields along a sampled replica's path is independent of both the sampled profile and the realization of the Gibbs measure.
\end{corollary}
\begin{proof}
For finite $T$, the case $n=m=1$ in \eqref{eq:polar} for $Z$ gives $\E [FH]=\E F\,\E H.$ This gives independence of the $Z_i^1$ in \eqref{eq:visited-array} on any two disjoint finite sets of sites. By site exchangeability the row is iid. The empirical measures of its field coordinates therefore converge almost surely to their deterministic one-site law. Given $G,m_1$, the uniform sites $v_i$ are iid, so the same empirical measures converge to the measure in the statement.
\end{proof}

\subsection{Reduction to one row per cluster}

\begin{proof}[Proof of Theorem~\ref{thm:cut}]
For $x=0$, the unique cluster $C_*$ has one cluster field row $(Y_i^1).$ Corollary~\ref{cor:path-site-law} at the single cut $\tau$ shows that the site law in \eqref{eq:dirzero} is deterministic. Averaging over $G$ identifies it with $\mu=\cL(Y_1^1)$. Conditional on $G$, the sites are iid uniform, so the root row has law $\mu^{\otimes\N}$.

Suppose $0<x<1$. Write $Y^\gamma=(Y_i^\gamma)_{i\ge1}$ for the row of cluster $C_\gamma$ in \eqref{eq:Yis}, and $\alpha_\ell$ for the label of the cluster visited by replica $\ell$. At the single cut $T=\{\tau\}$, the field row in \eqref{eq:visited-array} is $W^\ell=Y^{\alpha_\ell}=(Y_{C_\tau(\ell)}(v_i))_{i\ge1}$. We will obtain a prescribed tilt $g$ of the cluster rows $Y^\gamma$ by tilting the visited rows $W^\ell$ by $g^{1/x}$.

By Section~\ref{sec:replace}, the exchangeable rows $Y^\gamma$ are independent of the $\PD(x,0)$ weights $V=(V_\gamma)_\gamma$. Conditional on their de Finetti directing measure $\nu$ in \eqref{eq:dirnu}, we may therefore realize the rows as iid marks of law $\nu$ on the Poisson points whose normalized sizes are $V_\gamma$. Given $V$ and $Y$, the labels $\alpha_\ell$ are sampled independently with probabilities $V_\gamma$. A tilt $g^{1/x}(W_J)$ at a finite set $J$ of fresh sites changes these probabilities to
$$
 \widetilde V_\gamma
   =\frac{V_\gamma g^{1/x}(Y_J^\gamma)}{\sum_\eta V_\eta g^{1/x}(Y_J^\eta)}
    =\frac{u_\gamma g^{1/x}(Y_J^\gamma)}{\sum_\eta u_\eta g^{1/x}(Y_J^\eta)},
$$
where $(u_{\gamma})$ is the decreasing enumeration of a Poisson process with the intensity $x u^{-1-x}\,du.$ Conditional on $\nu$, the pairs $(u_{\gamma},Y^{\gamma})$ form a Poisson process with the intensity  $x u^{-1-x}\,du\,\nu(dy)$. By the marking formula of Bolthausen and Sznitman \cite[Proposition~A.2]{BS}, also given in \cite[Theorem~2.6]{SK}, the process $(u_{\gamma}g^{1/x}(Y_J^\gamma),Y^{\gamma})$ has the intensity
\begin{equation}\label{eq:marked-tilt}
 x u^{-1-x}\,du\, g(y_J)\nu(dy)
    =\nu(g)\,x u^{-1-x}\,du\,\nu_{g}(dy),
\end{equation}
where we denoted
$$
\nu(g)=\int g(y_J)\,\nu(dy),\qquad
\nu_g(dy)=\frac{g(y_J)\nu(dy)}{\nu(g)}.
$$
The factor $\nu(g)$ in the intensity rescales all the points $u_\gamma$ by $\nu(g)^{1/x}$, which cancels on normalization. Thus, conditional on $\nu$, the tilted weights $\widetilde V_\gamma$ in decreasing order again have law $\PD(x,0)$, and the marks $Y^\gamma$ in this order are iid with law $\nu_{g}$, independently of the weights.

In Lemma~\ref{lem:visited-fds} use the tilt $g(W_J)^{1/x}$, the observable $\varphi(W_J^1)$, and the test $\ind_{O_n}F(W_I^1,\ldots,W_I^n)$, where $O_n=\bigcap_{1\le a<b\le n}\{Q_{ab}<\tau\}$ is the event that $n$ replicas visit different $\tau$-clusters. By \eqref{eq:empiricalQ}, each $Q_{ab}$ can be recovered almost surely from the original spins on sites outside $I\cup J$; we can therefore insert $\ind_{O_n}$ by the same extension from cylinder tests as in \eqref{eq:off-fresh}, now applied to $Z$. Conditional on $\nu$, the probability of $O_n$ is $x^{n-1}$ both before and after the tilt, since the ranked weights have law $\PD(x,0)$ in either case.

Given $\nu$ and $O_n$, the visited rows are iid with law $\nu$ before the tilt and with law $\nu_g$ after it. The identity for the visited rows $W^\ell=Y^{\alpha_\ell}$ proved in Lemma \ref{lem:visited-fds} therefore becomes
$$
 x^{n-1}\E\bigl[\nu_g^{\otimes n}(F\varphi(Y_J^1))\bigr]
   =x^{n-1}\E\bigl[\nu^{\otimes n}(F)\bigr]\,\E\bigl[\nu_g(\varphi)\bigr]
$$
in terms of $(Y^\gamma).$ Cancelling $x^{n-1}$ and using \eqref{eq:dirnu} gives \eqref{eq:fdsY}.
\end{proof}

\section{Recursive cuts and finite termination}\label{sec:stop}

Now that the FdS identities have been transferred to the cluster fields, we can repeat the construction in the earlier sections, by treating them as new spins. Start with an array $X$ satisfying \eqref{eq:fds}, and consider a cut $\tau$ of its directing measure with $x(\tau)<1$. The cluster field $Y_{C_\gamma}$ is the profile of $C_\gamma$ from Section~\ref{sec:cluster}, and its value $Y_i^\gamma\in \cP(S)$ at site $i$ is a probability measure on $S$. If $0<x(\tau)<1$, Theorem~\ref{thm:cut} shows that the array with one row per $\tau$-cluster again satisfies \eqref{eq:fds}, so we can apply the same cut construction to it. At the second cut a field value belongs to $\cP(\cP(S))$. Sampling from it gives an element of $\cP(S)$, from which we can in turn draw a spin in $S$. This is the order of sampling along a path that we will use to build an MP trial. We choose each cut so that, for the spin tests under consideration, every replica profile is close to its cluster field. We then show that the recursive procedure stops after finitely many cuts.

\subsection{The successive cuts}

Fix a replica number $k\ge1$, a finite family $\mathcal B_0$ in the unit ball of $C(S)$ containing $1$. We wish to approximate spin moments 
$$
 \E \prod_{\ell\le k,\,i\le I} f_{\ell i}(X_i^\ell)
$$
on $k$ replicas and any finite number of sites $I$, for all tests $f_{\ell i}\in\mathcal B_0$, by the same average over an MP trial. Proposition \ref{prop:cut-reconstruction} and equation \eqref{eq:oneerror} will give one step in the construction, and their iteration will give rise to MP trials. Let us now describe the recursive construction precisely.

Let $S_0=S$ and, recursively, $S_{j+1}=\cP(S_j)$. For $f\in C(S_j)$, define $\widehat f\in C(S_{j+1})$ by
$$
 \widehat f(y)=\int_{S_j}f(t)\,y(dt),\qquad y\in S_{j+1}.
$$
Previously, we denoted this by $y(f)$ (and $y_f$), but the new notation $\widehat f(y)$ better emphasizes that we now view this as a test function of a new spin $y$ at the next level $j+1$.

Given  $\mathcal B_0$ above, let us redefine it by  $\mathcal B_0 := \{(f,1) : f\in \mathcal B_0 \}$, by concatenating each function $f$ with a formal multiplicity parameter $1$. Then, recursively define
\begin{equation}\label{eq:functions}
 \mathcal B_{j+1}=
 \left\{\left(\prod_{a=1}^p\widehat f_a,\ \sum_{a=1}^p d_a\right):
   (f_a,d_a)\in\mathcal B_j,\ p\ge1,\ \sum_{a=1}^p d_a\le k\right\},
\end{equation}
where formal multiplicities $d_a$ of functions $f_a\in C(S_j)$ add up when we multiply their transforms $\widehat f_a\in C(S_{j+1})$ at the next level. Multiplicity of $f$ at any level simply means how many functions in $C(S_0)$ were recursively transformed and multiplied at lower levels to produce this $f.$ We will also write $f\in\mathcal B_j$ when $(f,d)\in\mathcal B_j$ for some $d$.

Let $X^{(0)}=(X_i^\ell)$ be the original array of spins in $S=S_0$. Given the $S_j$-valued array $X^{(j)}$ satisfying \eqref{eq:fds}, fix a measure-determining family $\Phi\subseteq C(S_j)$ and deterministic weights as in \eqref{eq:Q}, with $\Phi$ containing the functions in $\mathcal B_j$. Use
$$Q,K_0,q_* \,\,\mbox{ and }\,\, L_f$$
for the overlap, its support, its maximum and the synchronization functions of this array $X^{(j)}$, as in Lemma~\ref{lem:sync}, suppressing the dependence on $j$. Let
\begin{equation}\label{eq:Djd}
 D_j(q)=\max_{f\in\mathcal B_j}\bigl(L_f(q_*)-L_f(q)\bigr),
 \qquad q\in K_0 .
\end{equation}
For a cut with lower endpoint $a$ within the clusters, \eqref{eq:within} identifies $D_j(a)$ with the largest squared $L^2$ distance between a profile mean $m_f$ and the mean $Y_{C,f}$ of its cluster field, over the tests $f\in\mathcal B_j$.

Fix a small tolerance parameter $\eta>0$. Since $D_j$ is continuous, nonincreasing, and zero at $q_*$, we can choose the lowest threshold in the support for which $D_j\le\eta^2$. Define
\begin{equation}\label{eq:choose}
 \tau_{j+1}=\min\{q\in K_0:D_j(q)\le\eta^2\},\qquad
 x_{j+1}=\Prb(Q<\tau_{j+1}).
\end{equation}
If $D_j(\min K_0)\le\eta^2$, the cut is at $\min K_0$ and there is a single cluster $C_*$. We retain its field row $(Y_{C_*}(v_i))_{i\ge1}$ and stop. Otherwise $0<x_{j+1}<1$. Indeed, $\tau_{j+1}>\min K_0$ gives $x_{j+1}>0$. If $\tau_{j+1}<q_*$, then $x_{j+1}<1$, and if $\tau_{j+1}=q_*$, continuity of $D_j$ and $\eta>0$ imply that $q_*$ is isolated in $K_0$ and hence is an atom.

For $0<x_{j+1}<1$, let $X^{(j+1)}$ be the array \eqref{eq:Yis} of $\tau_{j+1}$-cluster fields $(Y_i^\gamma)$ with one row per $\tau_{j+1}$-cluster. Its new spins take values in $S_{j+1}$, and Theorem~\ref{thm:cut} gives \eqref{eq:fds} for its own directing measure. Applying Lemma~\ref{lem:sync} to this new array gives the overlap and synchronization functions used to choose the next cut.

At the cut \eqref{eq:choose}, the endpoints 
\begin{equation}
a=\inf\supp\cL(Q\mid Q\ge \tau_{j+1}),\qquad
b=\sup\supp\cL(Q\mid Q<\tau_{j+1})
\quad\text{if }x_{j+1}>0,
\label{eq:abagain}
\end{equation}
in \eqref{eq:ab} satisfy
\begin{equation}\label{eq:sides}
 D_j(a)\le\eta^2,\qquad D_j(b)\ge\eta^2 \,\,\mbox{ if }\,\, x_{j+1}>0.
\end{equation}
Indeed, the two inequalities hold on the corresponding parts of the overlap support and extend to their endpoints by continuity. The first bound $D_j(a)\le\eta^2$ will be used together with \eqref{eq:oneerror} to control the error of replacing a test function $f$ on $S_j$ by its transform $Y(f)=\widehat{f}(Y)$ on $S_{j+1}.$ On the partition into $n$ distinct clusters there will be no error by Proposition~\ref{prop:cut-reconstruction}. The second bound $D_j(b)\ge\eta^2$ will be used to show that the recursive procedure in \eqref{eq:choose}  reaches a single cluster in finitely many steps.

\subsection{Second moments on the two sides of a cut}

Fix a step $j$ with the cut $\tau_{j+1}$ such that $x_{j+1}>0$. Keep $L_f$, and the cut endpoints $a,b$ from level $j$ as above, and write $Y=X^{(j+1)}$ for the resulting array of cluster fields. For $f\in\mathcal B_j$, evaluating $\widehat f$ on the observed spin $Y_i^\gamma=Y_{C_\gamma}(v_i)\in S_{j+1}$ gives
$$
 \widehat f(Y_i^\gamma)=Y_{C_\gamma,f}(v_i)
 = \int_{S_j}f(t)\,Y_i^\gamma(dt).
$$
Now let $p$ be a profile sampled from the directing measure of $Y$. At site $v$, its value $p(v)$ belongs to $\cP(S_{j+1})=S_{j+2}$. Averaging $\widehat f$ under this law gives
$$
 p_{\widehat f}\,(v)
   =\int_{S_{j+1}}\widehat f(y)\,p(v)(dy)
   =\doublehat{f}\bigl(p(v)\bigr).
$$
The following holds.
\begin{lemma}[Second moments across a cut]\label{lem:second}
For $a,b$ in \eqref{eq:abagain}, and every $f\in\mathcal B_j$,
\begin{align}
 \E\bigl[\widehat f(Y_1^1)^2\bigr]
   &=L_f(a),\label{eq:obsnorm}\\
 \|p_{\widehat f}\,\|_2^2
   &=L_f(b)\qquad\text{almost surely}.\label{eq:profnorm}
\end{align}
\end{lemma}
\begin{proof}
In the cluster representation \eqref{eq:Yis}, $\widehat f(Y_1^1)=Y_{C_1,f}(v_1)$. Integrating over the uniform site gives $\|Y_{C_1,f}\|_2^2=L_f(a)$ by \eqref{eq:within}.

By \eqref{eq:sync}, $\|p_{\widehat f}\,\|_2^2$ is the maximum of the support of the overlap
$$
\widetilde Q_{\widehat f}\,(p,p')=\int_0^1 p_{\widehat f}\,(v)\,p'_{\widehat f}\,(v)\,dv,
$$
of two profiles sampled from the directing measure of $Y$. To identify this last support, take two replicas of $X^{(j)}$ with profiles $m_1,m_2$ and overlap $Q=Q(m_1,m_2)$. Recall that $O_2=\{Q<\tau_{j+1}\}$ is the event that these replicas visit distinct clusters, and that $\Prb(O_2)=x_{j+1}>0$. For each $r\ge1$, write the $r$th moments of the two coordinate overlaps using two replicas at $r$ common sites:
\begin{align*}
 &\E\bigl[\widetilde Q_{\widehat f}^{\,r}\,\bigr]
   =\E\prod_{i=1}^r \widehat f(Y_i^1)\widehat f(Y_i^2)
   =\E\prod_{i=1}^r Y_i^1(f) Y_i^2(f),\\
 &\E\bigl[Q_f(m_1,m_2)^r\mid O_2\bigr]
   =\E\biggl[\prod_{i=1}^r
       f(X_i^{(j),1})f(X_i^{(j),2})\,\biggm|\,O_2\biggr].
\end{align*}
Indeed, given the two profiles in either array, the expected product at one site is their coordinate overlap, and the products at distinct sites are independent. In the second line, $O_2$ depends only on the two profiles. The right-hand sides agree by Proposition~\ref{prop:cut-reconstruction} with $n=2$, $I=r$, and all tests equal to $f$. Thus,
$$
 \cL(\widetilde Q_{\widehat f})
   =\cL\bigl(Q_f(m_1,m_2)\mid O_2\bigr)
   =\cL\bigl(L_f(Q)\mid Q<\tau_{j+1}\bigr),
$$
where the last equality uses \eqref{eq:sync} for $X^{(j)}$. By the definition of $b$ and the continuity and monotonicity of $L_f$, the support of this law has maximum $L_f(b)$. This proves \eqref{eq:profnorm}.
\end{proof}

\subsection{The one-site laws and finite termination}

\begin{proposition}[Finite termination]\label{prop:stop}
For $k,\mathcal B_0$ and $\eta>0$ as above, the rule \eqref{eq:choose} reaches a single cluster after finitely many cuts.
\end{proposition}
\begin{proof}
Suppose that every cut has positive parameter, so that $X^{(j)}$ is defined for all $j\ge0$, and let $\mu_j=\cL(X_1^{(j),1})$ be its one spin law. By \eqref{eq:barymu}, sampling $y\sim\mu_{j+1}$ and then drawing from $y$ gives $\mu_j$. We can therefore compare the one-site tests at all levels on a common probability space. Indeed, the laws $ \mu_N(dz_N)\,z_N(dz_{N-1})\cdots z_1(dz_0) $ are consistent in $N$ and define a sequence $Z_j\in S_j$ with marginals $\mu_j$. The sigma-fields $\cF_j=\sigma(Z_j,Z_{j+1},\ldots)$ are decreasing. 

Write $P_j$ for conditional expectation given $\cF_j$. The conditional law of $Z_j$ given $\cF_{j+1}$ is $Z_{j+1}$, so, given $f\in C(S_j),$
\begin{equation}\label{eq:projecttest}
 \begin{aligned}
 P_{j+1}f(Z_j)&=
\int_{S_j} f(z) Z_{j+1}(dz) 
 =\widehat f(Z_{j+1}),
 \\
P_{j+2}f(Z_j)&=
 \int_{S_{j+1}} \widehat f(z) Z_{j+2}(dz) 
= {\doublehat f}(Z_{j+2}).
  \end{aligned}
\end{equation}
At level $j$ choose $f\in\mathcal B_j$ attaining the maximum $D_j(b)$ in \eqref{eq:Djd} for $q=b$. Conditional Jensen's inequality for a spin given its directing profile and site gives 
$$
\E f(Z_j)^2
=\E \int_{S_j} f^2(t)\,m(v)(dt) 
\ge \E\Bigl(\int_{S_j} f(t)\,m(v)(dt)\Bigr)^2
= \|m_f\|_2^2 = L_f(q_*),
$$
by \eqref{eq:sync}. By \eqref{eq:obsnorm} at the next cut,
$$
 \|P_{j+2}f(Z_j)\|_2^2
 =\E\bigl[{\doublehat f}(Z_{j+2})^2\bigr]
=
L_{\widehat f}\,(\tilde a),  
$$
where $\tilde a$ is the analogue of $a$ at level $j+1,$ i.e. the infimum in the support of the overlap at or above the cut $\tau_{j+2}.$ For a directing profile $p$ of $X^{(j+1)}$, \eqref{eq:within} implies that
$$
L_{\widehat f}\,(\tilde a)\le \|p_{\widehat f}\,\|_2^2=L_f(b),
$$
where the last equality is \eqref{eq:profnorm} at the current cut. Therefore, $ \|P_{j+2}f(Z_j)\|_2^2 \le L_f(b).$ Since $P_{j+2}$ is an orthogonal projection and $P_j f(Z_j)=f(Z_j)$,
\begin{equation}\label{eq:twocutdrop}
 \|(P_j-P_{j+2})f(Z_j)\|_2^2
 \ge L_f(q_*)-L_f(b)=D_j(b)\ge\eta^2 .
\end{equation}
The test attaining \eqref{eq:twocutdrop} may vary with $j$. We claim that
$$
 \mathcal A=\bigcup_{j\ge0}\{f(Z_j):(f,d)\in\mathcal B_j \mbox{ for some } d\geq 1\}
$$
is relatively compact in $L^2$ on the common probability space of the $Z_j$. First observe that if $A$ is relatively compact in $L^2$, so is $\bigcup_j P_jA$. Indeed, let $E$ be a finite $\epsilon$-net for $A$. For each $e\in E$, the sequence $P_j e$ converges in $L^2$ by the reverse martingale convergence theorem. Thus $\bigcup_j P_jE$ is a finite union of relatively compact sets and has a finite $\epsilon$-net. By contractivity, whenever $\|u-e\|_2\le\epsilon$, we have $\|P_j u-P_j e\|_2\le\epsilon$ for every $j$. Hence the same net is a $2\epsilon$-net for $\bigcup_j P_jA$.

For $1\le d\le k$, let us consider functions in $\mathcal A$ of multiplicity $d$,
$$
 \mathcal A_d=\bigcup_{j\ge0}\{f(Z_j):(f,d)\in\mathcal B_j\}.
$$
We prove by induction on $d$ that $\mathcal A_d$ is relatively compact in $L^2$. Since $\mathcal A=\bigcup_{d=1}^k\mathcal A_d$, this proves the claim. For $d=1$, every variable has the form $P_j g(Z_0)$ for one of the finitely many $g\in\mathcal B_0$, by \eqref{eq:projecttest}. For $d>1$, let $s\le j$ be the last level at which two or more factors were multiplied to produce $f$. All later steps are single projections, so 
$$
 f(Z_j)=P_j\!\left[\prod_{a=1}^p P_s U_a\right],
 \qquad U_a=f_a(Z_{s-1}),\qquad p\ge2,
$$
where the multiplicities $d_a$ of the $f_a$ sum to $d$. Each $d_a<d$, so by induction and the observation above, the possible factors $P_s U_a$ of each multiplicity form a relatively compact family over all $s$. Their products also form a relatively compact family, since there are finitely many decompositions of $d$ and, for factors bounded by one,
$$
 \left\|\prod_a u_a-\prod_a v_a\right\|_2
 \le \sum_a\|u_a-v_a\|_2.
$$
Applying the observation once more to the outer projection $P_j$ proves the induction step. Since $d\le k$, the claim follows.

Finally, choose an attaining test $f_j$ at each level and put $u_j=f_j(Z_j)$. By relative compactness, $u_j\to u$ in $L^2$ along a subsequence. Since $P_j u$ converges in $L^2$, along this subsequence we have
$$
 \|(P_j-P_{j+2})u_j\|_2
 \le 2\|u_j-u\|_2+\|P_j u-P_{j+2}u\|_2
 \longrightarrow 0,
$$
contradicting \eqref{eq:twocutdrop}.
\end{proof}

\section{Reconstruction of the spin distribution}\label{sec:recon}

Let $r$ be the number of cuts with positive parameter in Section~\ref{sec:stop}. In the order in which the cuts were made their parameters are $x_1,\ldots,x_r$, and $X^{(j)}$ takes values in $S_j$ for $0\le j\le r$. The last cut, made in $X^{(r)}$, has parameter zero. Denote its single field row by $Y^*=(Y_i^*)_{i\ge1}$. By Theorem~\ref{thm:cut} its entries are iid with the deterministic law $\mu=\cL(Y_1^*)$ on $S_{r+1}=\cP(S_r)$. At one site, drawing an $S_r$-valued spin from $Y_i^*$ recovers the one-site law of $X^{(r)}$, by \eqref{eq:barymu}. To reconstruct several replicas we must also specify which of them draw from the same field at each preceding cut.

\subsection{Defining an MP trial}

\begin{definition}[\emph{Sampling law $\mathcal R_x(Y)$}]
Let $Y=(Y_i^\gamma)$ be a separately exchangeable array of $\cP(S_j)$-valued spins and let $0<x<1$. Define $\mathcal R_x(Y)$ to be the law of the following $S_j$-valued spin array. Independently of $Y$, draw weights $V=(V_\gamma)_{\gamma\ge1}$ with law $\PD(x,0)$. Given $V$ and $Y$, choose iid labels $\gamma_\ell$ with probabilities $V_\gamma$. Given the labels and fields, draw the spin at $(\ell,i)$ from $Y_i^{\gamma_\ell}$, independently for all $\ell,i$. Two visits to the same label $\gamma$ thus use the same field $Y_i^\gamma$ at every site $i$. For a single field row $Y^*=(Y_i^*)_{i\ge1}$ define $\mathcal R_0$ by assigning its label to every replica and using the same rule for the spin draws. These operations depend only on the law of the input array.
\end{definition}

Starting at the final cut, define laws $T^{(j)}$ on arrays of $S_j$-valued spins by
\begin{equation}\label{eq:trial-recursion}
 T^{(r)}=\mathcal R_0(Y^*),\qquad
 T^{(j)}=\mathcal R_{x_{j+1}}(T^{(j+1)}),\quad j=r-1,\ldots,0 .
\end{equation}
We first identify the spin law $T^{(0)}$ obtained when we return to the original space $S_0=S$.

\begin{lemma}[The reconstructed MP trial]\label{lem:weights}
The law $T^{(0)}$ is an MP trial of depth $r$. If $r\ge1$, its RPC parameters, in order from the root to the leaves, are
\begin{equation}\label{eq:exponents}
 \zeta_d=\prod_{h=1}^{r-d}x_h,\qquad 0\le d<r .
\end{equation}
\end{lemma}
\begin{proof}
The case $r=0$ follows from the definition of $\mathcal R_0$. For $r\ge1$, read \eqref{eq:trial-recursion} from the replicas toward the root. The replicas first choose leaf labels with $\PD(x_1,0)$ weights. At each subsequent step $h=2,\ldots,r$, the distinct labels from the preceding step choose their parents independently according to a fresh $\PD(x_h,0)$ mass partition. By the Bolthausen--Sznitman representation of the RPC \cite[Theorem~2.2]{BS}, these are precisely the sampling rules for the cascade with
$$
 \zeta_{r-1}=x_1,\qquad
 \frac{\zeta_{r-h}}{\zeta_{r-h+1}}=x_h,\quad 2\le h\le r.
$$
This gives \eqref{eq:exponents}.

The root row has iid entries with law $\mu=\cL(Y_1^*)$ on $S_{r+1}$. Choose a measurable $p\colon[0,1]\to S_{r+1}$ such that $p(U)$ has law $\mu$ for a uniform $U$ on $[0,1]$. Take iid uniform variables $Z_\beta^i$ at all vertices and sites, independently of the cascade, and set $y_*^i=p(Z_*^i)$. At site $i$, a vertex $\beta$ at depth $j<r$ carries a measure
$$y_\beta^i\in S_{r-j+1}=\cP(S_{r-j}).$$
Each child $\beta n$ uses its own uniform variable $Z_{\beta n}^i$ to draw a value $y_{\beta n}^i\in S_{r-j}$ from $y_\beta^i$. This draw is made once for that child and is shared by all paths through it. Using the same measurable sampling rule at every vertex of a given depth and composing these rules along a path, we obtain a single measurable function $h$ giving the leaf fields
$$
 m_\alpha^i=y_\alpha^i
   =h(Z_*^i,Z_{\alpha|1}^i,\ldots,Z_{\alpha|r}^i)
   \in S_1=\cP(S),
$$
as in \eqref{eq:trial}. Given these fields and the leaves $\alpha_\ell$ chosen by the replicas, we draw the spins $X_i^\ell$ independently with laws $m_{\alpha_\ell}^i$. These are precisely the sampling steps in \eqref{eq:trial-recursion}, so the resulting spin array has law $T^{(0)}$.
\end{proof}

\subsection{Approximating spin moments by an MP trial}

Finally, we show that the MP trial constructed in the previous section approximates the original array of spins. Fix the cut of $X^{(j)}$ with parameter $x=x_{j+1}$, and let $Y=(Y_i^\gamma)$ be its array of $\tau_{j+1}$-cluster fields, with a single row if $x=0$. To iterate the comparison in \eqref{eq:oneerror}, write
$$
 M_{X^{(j)}}(\boldsymbol f)
   =\E\prod_{\ell\le n,\,i\le I} f_{\ell i}(X_i^{(j),\ell}),
$$
and use the same notation for moments of other arrays and their laws.

Sampling back from $Y$ gives the law $\mathcal R_x(Y)$ on arrays of $S_j$-valued spins. The same sampling operation defines the trial at each level, so expressing $M_{\mathcal R_x(Y)}(\boldsymbol f)$ in terms of $M_Y$ will also give the exact recursion for the trial moments.

In the construction of $\mathcal R_x(Y)$, let $\Pi$ be the partition of the $n$ replicas induced by the chosen labels and write $p_x(\pi)=\Prb(\Pi=\pi)$. As in \eqref{eq:oneerror}, write $\pi=\{B_1,\ldots,B_p\}$, with the blocks ordered by first visit. All sums are over partitions of positive probability, so for $x=0$ only the single-block partition occurs. At site $i$, averaging the independent spin draws of the replicas in $B_b$ from their common field value $y$ combines their $|B_b|$ tests into the single test
$$
 f^\pi_{bi}(y)=\prod_{\ell\in B_b}y(f_{\ell i}),
 \qquad 1\le b\le p,\quad 1\le i\le I.
$$
We denote by $\boldsymbol f^\pi=(f^\pi_{bi})_{b\le p,\,i\le I}$ the resulting collection of tests at the next level. If we start with tests in $\mathcal B_0$ on at most $k$ replicas, then by \eqref{eq:functions} every test obtained at level $j$ belongs to $\mathcal B_j$. Each test carries the multiplicity, which is the number of original replicas that have merged through common blocks up to this level.

Conditional on $\Pi=\pi$, the $p$ visited field rows in this order have the law of $Y^1,\ldots,Y^p$, by row exchangeability and independence of the labels from $Y$. Thus the conditional moment is precisely the field moment in \eqref{eq:oneerror},
$$
 M_Y(\boldsymbol f^\pi)
 =\E\prod_{b=1}^p\prod_{i=1}^I f^\pi_{bi}(Y_i^b)
 =\E\prod_{b=1}^p\prod_{\ell\in B_b}\prod_{i=1}^I
       Y_i^b(f_{\ell i}).
$$
Averaging over $\pi$ gives
\begin{equation}\label{eq:mixture}
 M_{\mathcal R_x(Y)}(\boldsymbol f)
   =\sum_\pi p_x(\pi)\,M_Y(\boldsymbol f^\pi).
\end{equation}
The partition by visited clusters in $X^{(j)}$ has the same law $p_x$, so
$$
 M_{X^{(j)}}(\boldsymbol f)
 =\sum_\pi p_x(\pi)
   \E\!\left[\prod_{\ell\le n,\,i\le I}f_{\ell i}(X_i^{(j),\ell})
                 \,\middle|\,\Pi_{\tau_{j+1}}=\pi\right].
$$
At a positive cut $Y=X^{(j+1)}$. To include the final cut in the same notation, write $x_{r+1}=0$ and, for moment calculations, set $X^{(r+1)}=Y^*$ and $T^{(r+1)}=\cL(Y^*)$, where $Y^*$ is the single field row retained at that cut.

Let $e_j(\boldsymbol f,\pi)$ be the conditional spin moment in the last display minus $M_{X^{(j+1)}}(\boldsymbol f^\pi)$. For $f_{\ell i}\in\mathcal B_j$, the estimate \eqref{eq:oneerror} with $D_j(a)\le\eta^2$, together with the exact comparison for distinct clusters in Proposition~\ref{prop:cut-reconstruction}, gives
\begin{equation}\label{eq:local-moment-error}
 |e_j(\boldsymbol f,\pi)|\le nI\eta\,\ind_{\{p<n\}}.
\end{equation}
Since $T^{(j)}=\mathcal R_x(T^{(j+1)})$, applying \eqref{eq:mixture} to the trial gives the same partition probabilities and the same block tests. We can therefore write the two recursions side by side for $0\le j\le r$,
\begin{equation}\label{eq:moment-recursions}
\begin{aligned}
 M_{X^{(j)}}(\boldsymbol f)
   &=\sum_\pi p_x(\pi)
       \bigl(M_{X^{(j+1)}}(\boldsymbol f^\pi)
                    +e_j(\boldsymbol f,\pi)\bigr),\\
 M_{T^{(j)}}(\boldsymbol f)
   &=\sum_\pi p_x(\pi)\,M_{T^{(j+1)}}(\boldsymbol f^\pi).
\end{aligned}
\end{equation}

\begin{proposition}\label{prop:error}
For $k,\mathcal B_0,\eta$ as in Section~\ref{sec:stop}, the trial $T^{(0)}$ satisfies
\begin{equation}\label{eq:window}
 \big|M_X(\boldsymbol f)-M_{T^{(0)}}(\boldsymbol f)\big|
       \le k(k-1)I\eta
\end{equation}
for every $I\ge1$ and every choice of tests $f_{\ell i}\in\mathcal B_0$ on $k$ replicas and $I$ sites.
\end{proposition}

\begin{proof}
Write the iterated sums in \eqref{eq:moment-recursions} as an expectation over a common sequence of partitions. Start with $n_0=k$ and $\boldsymbol f^{(0)}=\boldsymbol f$. At step $j$, given the preceding partitions, draw a partition $\pi_j$ of the $n_j$ current rows with law $p_{x_{j+1}}$, and set
$$
 n_{j+1}=|\pi_j|,\qquad
 \boldsymbol f^{(j+1)}=(\boldsymbol f^{(j)})^{\pi_j}.
$$
Thus each block $B_b$ becomes one row at the next level, carrying one test at each site. If its rows had multiplicities $d_\ell$, the new test in $\mathcal B_{j+1}$ has multiplicity $\sum_{\ell\in B_b}d_\ell$ by \eqref{eq:functions}. The total multiplicity remains $k$, so all tests along the sequence belong to the required families.

For each sequence of partitions, the two expansions end with the same moment 
$$
 M_{X^{(r+1)}}(\boldsymbol f^{(r+1)})
 =
  M_{T^{(r+1)}}(\boldsymbol f^{(r+1)})
  =
M_{Y^*}(\boldsymbol f^{(r+1)})
$$ 
of the root field row. Subtracting them therefore gives
$$
 M_X(\boldsymbol f)-M_{T^{(0)}}(\boldsymbol f)
   =\E_{\pi}\sum_{j=0}^r e_j(\boldsymbol f^{(j)},\pi_j),
$$
where $\E_{\pi}$ averages over the partitions just described. By \eqref{eq:local-moment-error}, a step contributes an error only when $n_{j+1}<n_j$, and its magnitude is then at most $n_jI\eta\le kI\eta$. Along every sequence,
$$
 k=n_0\ge n_1\ge\cdots\ge n_{r+1}=1,
$$
so at most $k-1$ steps contribute. This gives \eqref{eq:window}.
\end{proof}

\begin{proof}[Proof of the approximation in Theorem~\ref{thm:main}]
Choose $1=f_1,f_2,\ldots$ dense in the unit ball of $C(S)$. For each $m\ge1$, apply Proposition~\ref{prop:error} with $m$ replicas, $\mathcal B_0=\{f_1,\ldots,f_m\}$, and $\eta=m^{-4}$, and denote the resulting MP trial by $T_m$. Taking $m$ sites in \eqref{eq:window}, we obtain
$$
 \big|M_{T_m}(\boldsymbol g)-M_X(\boldsymbol g)\big|
 \le m(m-1)m\,m^{-4}\le \frac1m
$$
for every choice of tests $g_{\ell i}\in\{f_1,\ldots,f_m\}$ on the $m\times m$ square of spins.

Now fix a rectangle of $k$ replicas and $I$ sites, and fix tests $h_{\ell i}$ in the unit ball of $C(S)$ on this rectangle. Given $\delta>0$, choose each $g_{\ell i}$ from the dense family so that $\|h_{\ell i}-g_{\ell i}\|_\infty<\delta$. For all sufficiently large $m$, the rectangle lies in the $m\times m$ square and every chosen $g_{\ell i}$ belongs to $\{f_1,\ldots,f_m\}$. Putting $1$ on the unused entries gives the bound $1/m$ for the product of the $g_{\ell i}$ on our rectangle. Replacing its factors one at a time by the $h_{\ell i}$ changes the product by at most $kI\delta$. Hence
$$
 \big|M_{T_m}(\boldsymbol h)-M_X(\boldsymbol h)\big|
 \le \frac1m+2kI\delta .
$$
Letting $m\to\infty$ and then $\delta\downarrow0$ proves convergence of the expectations of these products.

Their linear span is an algebra containing the constants and separating the points of $S^{k\times I}$. By Stone--Weierstrass it is uniformly dense in $C(S^{k\times I})$, so expectations converge for every continuous test on the fixed rectangle. This proves \eqref{eq:weakgoal}. Since continuous functions depending on finitely many entries are uniformly dense in $C(S^{\mathbb N\times\mathbb N})$, the same sequence $T_m$ converges weakly to the law of $X$ on the full spin array.

If $S$ is finite, the indicator of each configuration on a fixed rectangle is continuous. Thus \eqref{eq:weakgoal} gives convergence of every point probability, and summing their absolute differences over the finitely many configurations gives convergence in total variation.

For multioverlaps, take finite sets of replica indices $A_1,\ldots,A_p$ and continuous tests $f_{a\ell}$ for $\ell\in A_a$. Under both the original law and each trial, conditioning on the replica profiles and using a different site for each factor gives
\begin{equation}\label{eq:moment}
 \E\prod_{a=1}^p R_{A_a,\boldsymbol f_a}
   =\E\prod_{a=1}^p\prod_{\ell\in A_a}f_{a\ell}(X_a^\ell).
\end{equation}
The right-hand side is the expectation of a continuous test on a finite rectangle. The sets $A_a$ may overlap, and a factor may be repeated by using a fresh site. Thus \eqref{eq:weakgoal} gives convergence of all mixed moments of any fixed finite collection of multioverlaps. Their joint laws are supported on a common compact box, so convergence of these moments gives weak convergence of the joint laws.
\end{proof}

\appendix
\section{A local Poisson perturbation and the FdS identities}\label{sec:pert}

Let $H_N$ be a Hamiltonian on $S^N$ whose law is invariant under permutations of the sites, as in Section~\ref{sec:results}. Assume that its log partition function is integrable. In \eqref{eq:fds}, the observable $\varphi$ and the tilt $g=e^b$ are evaluated on the same tuple of fresh sites. We therefore perturb $H_N$ by Poisson sums of local terms of the form $b+u\delta\varphi$. Differentiating one such term in $u$ gives $\delta\varphi$, while adding one term multiplies the Gibbs weight by $e^{b+u\delta\varphi}$. We use each pair $(\varphi,b)$ at a sequence of scales $\delta\downarrow0$ in order to recover the desired tilt $e^b$ after taking a spin limit.

Choose $s_N\to\infty$ with $s_N=o(N)$. For each $p\ge1$, choose a countable uniformly dense subset $\mathcal D_p$ of $C(S^p)\times C(S^p)$. Enumerate all choices of $p\ge1$, $(\varphi,b)\in\mathcal D_p$, and $m\ge1$ as $(p_j,\varphi_j,b_j,m_j)_{j\ge1}$, and put $\delta_j=2^{-m_j}$. Choose rates $c_j>0$ such that
\begin{equation}\label{eq:rates}
 M_j=1+\|b_j\|_\infty+2\delta_j\|\varphi_j\|_\infty,\qquad
 \sum_j c_j M_j^2<\infty .
\end{equation}
Independently of $H_N$, take independent $P_{N,j}\sim\Pois(c_js_N)$. For each of the $P_{N,j}$ terms of type $j$, draw an ordered tuple $J_{j,k}$ of $p_j$ sites independently and uniformly from $\{1,\ldots,N\}$, with replacement. All site draws are independent of the counts and of $H_N$. For $J=(i_1,\ldots,i_p)$, write $\sigma_J=(\sigma_{i_1},\ldots,\sigma_{i_p})$. With parameters $\boldsymbol u=(u_j)_{j\ge1}\in[1,2]^\N$, the perturbation is
\begin{equation}\label{eq:pertH}
 H_N^{\mathrm{add}}(\sigma;\boldsymbol u)
  =\sum_j\sum_{k=1}^{P_{N,j}}
       \bigl(b_j(\sigma_{J_{j,k}})
                  +u_j\delta_j\varphi_j(\sigma_{J_{j,k}})\bigr).
\end{equation}
The expected number of terms is $s_N\sum_jc_j<\infty$, so the sum is finite almost surely. Write $Z_N(\boldsymbol u)$ and $Z_N^0$ for the perturbed and original partition functions. Since adding a term of type $j$ changes the log partition function by at most $M_j$, the total cost of the perturbation per spin satisfies
$$
 \sup_{\boldsymbol u\in[1,2]^\N}
 \frac1N\E\big|\log Z_N(\boldsymbol u)-\log Z_N^0\big|
 \le \frac{s_N}{N}\sum_jc_jM_j\longrightarrow0 .
$$

We also need $s_N$ to dominate the disorder fluctuations of the log partition function. Let $d\boldsymbol u$ denote product uniform probability measure on $[1,2]^\N$. It suffices to assume that
\begin{equation}\label{eq:concentration}
 a_N:=\int_{[1,2]^\N}
     \E\big|\log Z_N(\boldsymbol u)-\E\log Z_N(\boldsymbol u)\big|
        \,d\boldsymbol u=o(s_N).
\end{equation}
Here both expectations are over the disorder at fixed $\boldsymbol u$.

\begin{theorem}[Local identities under a small perturbation]\label{thm:perturb}
Under \eqref{eq:concentration} there are deterministic choices $\boldsymbol u^{(N)}\in[1,2]^\N$ such that every subsequential spin limit for $H_N+H_N^{\mathrm{add}}(\,\cdot\,;\boldsymbol u^{(N)})$ satisfies \eqref{eq:fds}.
\end{theorem}

\begin{example}
For a given model, one can often choose $s_N$ directly from its usual concentration estimate. Suppose the variance of the log partition function over the original disorder is at most $v_N^2$ after adding any deterministic bounded potential to $H_N$. Then
$$
 \sup_{\boldsymbol u\in[1,2]^\N}
 \operatorname{Var}\bigl(\log Z_N(\boldsymbol u)\bigr)
 \le v_N^2+s_N\sum_jc_jM_j^2 .
$$
Indeed, fix $\boldsymbol u$. For each $j$ and each ordered tuple $J\in\{1,\ldots,N\}^{p_j}$, let $P_{j,J}$ count the terms of type $j$ placed at $J$. By Poisson splitting, these counts are independent, with $P_{j,J}\sim\Pois(c_js_N/N^{p_j})$. Given the counts $\boldsymbol P=(P_{j,J})$, the added Hamiltonian is a deterministic bounded potential, so the conditional variance of $\log Z_N(\boldsymbol u)$ is at most $v_N^2$.

Write $L(\boldsymbol P)=\E[\log Z_N(\boldsymbol u)\mid\boldsymbol P]$ for the conditional mean. Changing $P_{j,J}$ by $d$ adds $d\bigl(b_j(\sigma_J)+u_j\delta_j\varphi_j(\sigma_J)\bigr)$ to the Hamiltonian. This changes the log partition function by at most $M_j|d|$, and the same bound holds after averaging over $H_N$. Thus, writing $P'_{j,J}$ for an independent copy of $P_{j,J}$, the Efron--Stein inequality gives
$$
 \operatorname{Var} L(\boldsymbol P)
 \le \frac12\sum_{j,J} M_j^2\,\E\bigl[(P_{j,J}-P'_{j,J})^2\bigr]
 = \sum_j M_j^2
      \sum_{J\in\{1,\ldots,N\}^{p_j}}\frac{c_js_N}{N^{p_j}}
 = s_N\sum_j c_jM_j^2 .
$$
The claimed bound follows from the law of total variance. Thus any
\begin{equation}
s_N\to\infty\quad \mbox{ such that }\quad v_N=o(s_N) \,\,\mbox{ and }\,\, s_N=o(N)
\end{equation} 
satisfies both the concentration and the free-energy requirements.

For example, suppose $H_N$ is a sum of $\Pois(\lambda N)$ independent clauses with common law $\theta$. Adding a clause changes the log partition function by $\log\br{e^\theta}$, whose absolute value is at most $\|\theta\|_\infty$ for any Gibbs measure. At a fixed number $k$ of clauses, revealing them one at a time gives a variance bound of order $k\E\|\theta\|_\infty^2$, and the conditional mean changes by at most $\E\|\theta\|_\infty$ per additional clause. Since the Poisson count has variance $\lambda N$, the law of total variance gives $v_N^2=O(\lambda N\E\|\theta\|_\infty^2)$, as in the proof of Lemma~1 in \cite{HEPS}. For a fixed number $O(N)$ of independent clauses, resampling one clause and applying the Efron--Stein inequality gives the same order. At fixed inverse temperature $\beta$, the clause norm is at most $\beta$ for random $K$-SAT and for the standard diluted Potts interaction, and is $\beta|J|$ for the diluted $p$-spin interaction with coupling $J$ \cite{PT,MP-Potts}. In all three models, assuming $\E J^2<\infty$ in the $p$-spin case, this gives $v_N=O(\sqrt N)$. One may therefore take $s_N=N^\gamma$ for any $1/2<\gamma<1$, for instance $s_N=N^{3/4}$. The same choice works for a Gaussian mixed $p$-spin Hamiltonian with $\sup_\sigma\operatorname{Var} H_N(\sigma)\le CN$. \qed
\end{example}

To prove the theorem, fix $j$ and abbreviate $s=c_js_N$, $\delta=\delta_j$, $\varphi=\varphi_j$, and $b=b_j$. The observable obtained by differentiating in $u_j$ the terms of type $j$ is, up to the factor $\delta$,
$$
 T(\sigma)=\sum_{k=1}^{P_{N,j}}\varphi(\sigma_{J_{j,k}}).
$$
Brackets below denote Gibbs expectation for the perturbed Hamiltonian at the indicated parameters.

\begin{lemma}\label{lem:pa}
For each fixed $j$, \eqref{eq:concentration} implies
$$
 \int D_{N,j}(\boldsymbol u)\,d\boldsymbol u\longrightarrow0,\qquad
 \mbox{ where }\,\, D_{N,j}(\boldsymbol u)
   =\E\Big\langle\big|T/s-\E\br{T/s}\big|\Big\rangle .
$$
If the fluctuation bound in \eqref{eq:concentration} holds uniformly in $\boldsymbol u$, the integral of $D_{N,j}$ in $u_j$ alone tends to zero uniformly in the remaining parameters.
\end{lemma}
\begin{proof}
Hold the other parameters fixed and write $u=u_j$, $\Phi(u)=s^{-1}\log Z_N(\boldsymbol u)$, and $\bar\Phi(u)=\E\Phi(u)$. Then
$$
 \Phi'(u)=\delta\br{T/s},\qquad
 \Phi''(u)=\frac{\delta^2}{s}\bigl(\br{T^2}-\br T^2\bigr).
$$
Since $|T|\le P_{N,j}\|\varphi\|_\infty$, we have $\E|\Phi'(u)|\le\delta\|\varphi\|_\infty$ and $\bar\Phi'=\E\Phi'$. Integrating $\E\Phi''$ from $1$ to $2$ therefore gives the variance bound
$$
 \int_1^2\E\left\langle
       \left(\frac{T-\br T}{s}\right)^2\right\rangle\,du
 \le \frac{2\|\varphi\|_\infty}{\delta s}.
$$
Cauchy--Schwarz and the fact that $s=c_js_N\to\infty$ for fixed $j$ imply that $\int \E\langle\big|T/s-\br{T/s}\big|\rangle\,du \to 0.$

It remains to control $\Phi'-\bar\Phi'$. For $0<h<1/2$ and $1\le u\le 2-h$, the forward difference quotient $\Delta_h\Phi(u)=(\Phi(u+h)-\Phi(u))/h$ lies between $\Phi'(u)$ and $\Phi'(u+h)$ by convexity. Consequently
$$
 \int_1^{2-h}\E|\Delta_h\Phi(u)-\Phi'(u)|\,du
 \le\int_1^{2-h}\bigl(\bar\Phi'(u+h)-\bar\Phi'(u)\bigr)\,du
 \le 2h\delta\|\varphi\|_\infty ,
$$
and the same bound holds for $\bar\Phi$. By \eqref{eq:concentration}, the integral of $\E|\Delta_h\Phi-\Delta_h\bar\Phi|$ over all parameters with $u_j\le 2-h$ is at most $2a_N/(hs)$. On the remaining interval of length $h$, use $\E|\Phi'-\bar\Phi'|\le2\delta\|\varphi\|_\infty$. Together these bounds give
$$
 \int\E|\Phi'-\bar\Phi'|\,d\boldsymbol u
 \le \frac{2a_N}{hs}+6h\delta\|\varphi\|_\infty .
$$
Let $N\to\infty$ and then $h\downarrow0$. Dividing by $\delta$ controls the disorder fluctuation of $\br{T/s}$. Under a uniform fluctuation bound, the same estimates hold with the other parameters fixed, replacing $a_N$ by the supremum of the mean absolute fluctuation.
\end{proof}

\begin{proof}[Proof of Theorem~\ref{thm:perturb}]
We first choose the parameters simultaneously for all perturbation types. Let 
$$
D_N=\sum_j2^{-j}\min\{1,D_{N,j}\}.$$ 
By Lemma~\ref{lem:pa} and dominated convergence, $\int D_N\,d\boldsymbol u\to0$. Choose $\boldsymbol u^{(N)}$ such that $D_N(\boldsymbol u^{(N)})\le\int D_N\,d\boldsymbol u+1/N$. Then $D_{N,j}(\boldsymbol u^{(N)})\to0$ for each fixed $j$. In particular, for every bounded test $F$ of the first $n$ replicas on a fixed finite set $I$ of sites,
$$
 \left|\E\br{F\,T(\sigma^1)/s}-\E\br F\,\E\br{T/s}\right|
 \le \|F\|_\infty D_{N,j}(\boldsymbol u^{(N)})\longrightarrow0 .
$$
Let $J$ be an independent uniform ordered $p_j$-tuple of sites and put $g_u=e^{b+u\delta\varphi}$, where $u=u_j^{(N)}$. Then, we can identify the two moments on the left-hand side as
\begin{equation} 
\begin{aligned}
 \E\br{F\,T(\sigma^1)/s}
 &=\E\frac{\br{F\,\varphi(\sigma_J^1)\prod_{\ell=1}^n
                       g_u(\sigma_J^\ell)}}{\br{g_u(\sigma_J)}^n},
                       \\
 \E\br{T/s}
 &=\E\frac{\br{\varphi(\sigma_J)g_u(\sigma_J)}}{\br{g_u(\sigma_J)}} .
 \label{eq:mecke}
\end{aligned}
\end{equation}
Indeed, condition on $P_{N,j}=k$, and write $J_1,\ldots,J_k$ for the tuples of the $k$ terms of type $j$. Denote the corresponding Gibbs average by $\br{\,\cdot\,}_k$, with all other terms of the Hamiltonian included as before. By symmetry of the tuples, all $k$ summands in $T(\sigma^1)$ have the same expectation. Hence
$$
 \E\br{F\,T(\sigma^1)/s}
 =\sum_{k\ge1}e^{-s}\frac{s^k}{k!}\,\frac{k}{s}\,
     \E\br{F\,\varphi(\sigma_{J_1}^1)}_k .
$$
Now remove the term at $J_1$ in the Hamiltonian, and let $\br{\,\cdot\,}_{k-1}$ denote the Gibbs average with the remaining $k-1$ terms of type $j$. This gives
$$
 \br{F\,\varphi(\sigma_{J_1}^1)}_k
 =\frac{\br{F\,\varphi(\sigma_{J_1}^1)
               \prod_{\ell=1}^n g_u(\sigma_{J_1}^\ell)}_{k-1}}
        {\br{g_u(\sigma_{J_1})}_{k-1}^{\,n}} .
$$
Here $J_1$ is independent of the Gibbs measure with the term removed, so it plays the role of the independent uniform tuple $J$. Since $ \frac{k}{s}\,e^{-s}\frac{s^k}{k!} =e^{-s}\frac{s^{k-1}}{(k-1)!}, $ the sum over $k-1\ge0$ averages the remaining terms with their original Poisson law. This gives the first identity. The second follows by taking $n=1$ and $F=1$.

The probability that $J$ repeats a site or meets $I$ is at most $(\binom{p_j}{2}+p_j|I|)/N$. On the complementary event, site exchangeability allows us to use any fixed ordered tuple of $p_j$ distinct sites outside $I$. The error in this replacement tends to zero, since the ratios in \eqref{eq:mecke} are bounded for fixed $\varphi,b,n,F$, uniformly in $u$ and $\delta\le1/2$.

Now take any subsequential spin limit for the chosen parameters and let $F$ be continuous. Fix $p$ and $(\varphi,b)\in\mathcal D_p$. For each $m$, use the index $j$ for this pair and $\delta=2^{-m}$. By the bound on $D_{N,j}$ and \eqref{eq:mecke}, the two sides of \eqref{eq:fds} on the fixed fresh sites, with tilt 
$$
g_{u_j^{(N)}} =\exp\left(b+u_j^{(N)}\delta\varphi\right)
$$
differ by an error tending to zero as $N\to\infty$. Substituting $e^b$ changes this difference by at most $C(\varphi,b,n)\|F\|_\infty\,2^{-m}$, since the tilts differ uniformly by $O(2^{-m})$ and lie in a common compact subinterval of $(0,\infty)$. With the fixed tilt $e^b$, the ratios pass to the spin limit, because they can be approximated by averages of spin tests over finitely many replicas. For example, on $[\inf e^b,\sup e^b]$, approximate $z^{-n}$ and $z^{-1}$ uniformly by polynomials. A power $\br{e^{b(\sigma_J)}}^k$ is a Gibbs average over $k$ additional replicas on the same sites, so each polynomial term is an expectation of a continuous function of finitely many spins.

The limiting error is thus at most $C(\varphi,b,n)\|F\|_\infty\,2^{-m}$ for every $m$. Letting $m\to\infty$ proves \eqref{eq:fds} for this pair. Uniform approximation extends it to all continuous $\varphi$ and $b=\log g$. Lemma~\ref{lem:pol} now extends \eqref{eq:fds} to all the stated Borel tests.
\end{proof}

\end{document}